\documentclass[11pt]{article}

\usepackage[T1]{fontenc}
\usepackage[utf8]{inputenc}
\usepackage{lmodern}
\usepackage[a4paper,margin=30mm]{geometry}
\usepackage{amsmath,amssymb,amsfonts,amsthm,mathtools}
\usepackage{microtype}
\usepackage{enumitem}
\usepackage{xcolor}
\usepackage{booktabs}
\usepackage{hyperref}

\hypersetup{
  colorlinks=true,
  linkcolor=blue!45!black,
  citecolor=blue!45!black,
  urlcolor=blue!45!black,
  pdftitle={Structure of M\"obius Regular p-Maps}
}
\allowdisplaybreaks
\setlist[enumerate]{label=\textup{(\roman*)},leftmargin=2.2em}
\setlist[itemize]{leftmargin=2.2em}

\newtheorem{theorem}{Theorem}[section]
\newtheorem{prop}[theorem]{Proposition}
\newtheorem{lem}[theorem]{Lemma}
\newtheorem{coro}[theorem]{Corollary}
\theoremstyle{definition}
\newtheorem{defi}[theorem]{Definition}

\theoremstyle{remark}
\newtheorem{rem}[theorem]{Remark}

\newcommand{\MM}{\mathcal M}
\newcommand{\Aut}{\operatorname{Aut}}
\newcommand{\Hom}{\operatorname{Hom}}
\newcommand{\End}{\operatorname{End}}
\newcommand{\sgn}{\operatorname{sgn}}
\newcommand{\GL}{\operatorname{GL}}
\newcommand{\SO}{\operatorname{SO}}
\newcommand{\F}{\mathbb F}
\newcommand{\Z}{\mathbb Z}

\newcommand{\stephead}[1]{%
  \leavevmode\par\smallskip\noindent\textit{#1}\par\nopagebreak\smallskip\noindent}

\begin{document}

\begin{center}
  {\LARGE\bfseries Structure of M\"obius regular \(p\)-maps\par}
  \vspace{1em}
  {\large Xiaogang Li,\quad Yao Tian\textsuperscript{*},\quad and\quad Yifan Wang\par}
\end{center}
\begingroup
\renewcommand{\thefootnote}{\fnsymbol{footnote}}
\footnotetext[1]{Corresponding author. Email: \href{mailto:tianyao202108@163.com}{tianyao202108@163.com}.}
\endgroup

\begin{abstract}
We study M\"obius regular maps with \(p^n\) vertices, where \(p\) is prime
and \(n\ge1\). Apart from the two-vertex map of valency two, all such
maps have \(p=3\), and their automorphism groups \(G\) satisfy
\(G/O_3(G)\cong S_4\), where \(O_3(G)\) is the largest normal
\(3\)-subgroup of \(G\). We classify the maps with abelian \(3\)-core
and classify all minimal regular quotients with nonabelian \(3\)-core.
The latter consist of the two exceptional maps \(\MM_*\) and \(\MM_{\mathrm{II}}\),
together with, for each integer \(\zeta\ge1\), a pair of nonisomorphic
maps \(\MM_{\zeta,\varepsilon}\) with \(\varepsilon=\pm1\).
The two members of a pair have the same
automorphism group and type; they are distinguished by the sign
\(\varepsilon\) in the relation \(u_1^{3^\zeta}=[u_2,u_3]^\varepsilon\),
where \(u_1=(rt)^4\), \(u_2=u_1^{\ell r}\) and \(u_3=u_1^{r\ell}\)
are words in the distinguished generators \(r,t,\ell\). The least number of vertices for a
nonabelian \(3\)-core is \(243\), attained exactly by the two maps
\(\MM_{1,1}\) and \(\MM_{1,-1}\). Finally, we construct maps whose \(3\)-cores have arbitrarily
large nilpotency class at derived length two, and maps whose \(3\)-cores
have any prescribed positive derived length.
\end{abstract}

\noindent\textit{2020 Mathematics Subject Classification.}
Primary 05C10, secondary 20B25, 20D15.\\
\textit{Keywords.} M\"obius regular map, regular \(p\)-map, modular
representation, automorphism group, group of class two.

\section{Introduction}\label{sec:introduction}

A map is a cellular embedding of a finite connected graph in a compact
connected surface: we allow loops and multiple edges, and require every
component of the complement of the graph to be an open disc. The
vertices, edges and faces of the embedding are the cells of the map.
A flag records a
vertex, an edge and a face together with their local incidences, so that
distinct occurrences of the same cells are distinguished. Equivalently,
a flag is a small triangle in the barycentric subdivision; in the
algebraic model below the flag set is identified with the automorphism
group \(G\).
Automorphisms are incidence-preserving permutations of the flags; they
preserve the three types of flag adjacency. An automorphism fixing one
flag fixes every flag, by connectedness, so the automorphism group acts
semiregularly on flags. Thus a map is \emph{regular}
if its automorphism group is transitive, and hence regular, on flags
\cite{GardinerEtAl1999,GrossTucker1987,JonesSingerman1978}. Regular maps
also admit equivalent descriptions in terms of generating triples of
involutions and of coset geometries (the cells are the cosets of the
cell stabilizers); we use the following algebraic model.

Algebraically, a regular map may be represented as
\(\MM(G;r,t,\ell)\), where \(r,t,\ell\) are generating involutions of a
finite group \(G\) with \(t\ell=\ell t\); we call such a triple an
\emph{admissible generating triple} of \(G\). Equivalently, \(G\) is a
finite quotient of the universal group
\[
 \langle r,t,\ell\mid r^2=t^2=\ell^2=(t\ell)^2=1\rangle .
\]
The group \(G\) is the full automorphism group of the map, and the
subgroups \(\langle r,t\rangle,\langle t,\ell\rangle,\langle r,\ell\rangle\)
are the stabilizers of a vertex, an edge and a face, respectively
(Definition~\ref{def:algebraic-map}). The valency is \(|rt|\) and the
face length is \(|r\ell|\). The classification of regular maps can
therefore be translated into the determination of admissible generating
triples in finite groups; for a fixed \(G\), isomorphism classes of maps
correspond to the \(\Aut(G)\)-orbits of such triples.

A regular map is \emph{M\"obius} if each pair of distinct adjacent
vertices is joined by exactly two edges and each such doubled edge is
the centre line of a M\"obius band. We consider maps with at least two
vertices, so edge transitivity rules out loops. Wilson introduced these
maps under the name \emph{cantankerous maps} \cite{Wilson1989}; he proved
in particular that the underlying graph of a nontrivial M\"obius regular
map has edge multiplicity two, and that a sufficiently small
neighbourhood of a doubled edge is nonorientable. M\"obius regular maps
are therefore fundamental in the study of regular embeddings of graphs
with multiple edges.
Li and \v{S}ir\'a\v{n} developed their algebraic theory
\cite{LiSiran2005,LiSiran2007}: if the valency is \(2k\), then the
automorphism group contains a vertex stabilizer
\(H_0\cong\mathbb D_{4k}\) and a doubled-edge stabilizer \(J\cong\mathbb D_8\)
such that \(H_0\cap J\cong\Z_2^2\), the centres of \(H_0\) and \(J\) are
distinct, and \(\langle H_0,J\rangle=G\). Equivalently, for valency \(2k\)
the M\"obius property is encoded by a single relation involving the
central involution \((rt)^k\) of \(H_0\); this gives an effective way to
decide whether a given regular map is M\"obius from the subgroup
structure of its automorphism group. Their theory also reveals further
connections: M\"obius regular maps of valency six correspond to connected
cubic graphs admitting sharply \(3\)-arc-transitive group actions,
suitable projective linear groups yield infinite families of examples,
and every M\"obius regular map is self-Petrie \cite{LiSiran2007}.
Previous classification results concern, among
other cases, regular embeddings of cycles with multiple edges
\cite{HuNedelaSkovieraWang2015} and maps on \(pq\) vertices for distinct
primes \(p,q\) \cite{WangDu2011,WangDu2019}. These works rely heavily
on the structure theory of finite permutation groups.

\begin{defi}\label{def:p-map}
A map is a \emph{\(p\)-map} if its number of vertices is \(p^n\) for
a prime \(p\) and an integer \(n\ge1\). A regular \(p\)-map is
\emph{normal} if its automorphism group has a normal Sylow \(p\)-subgroup.
\end{defi}

Du, Tian and Li \cite[Theorem~1.4]{DuTianLi2023} showed that
regular \(p\)-maps have solvable automorphism groups and are normal
unless \(p=2\) or \(3\). In the nonnormal
case with \(p=3\), the regular quotient by the \(3\)-core \(O_3(G)\),
the largest normal \(3\)-subgroup of \(G\), has automorphism group
\(S_4\), that is, \(\Aut(\MM)/O_3(\Aut(\MM))\cong S_4\). This quotient
need not be unbranched: for instance in \(\MM(1,1)\) the element
\((rt)^4\in O_3(G)\) is nontrivial, so the quotient lowers the valency
from \(12\) to \(4\). We therefore use the term regular quotient
throughout, and reserve \emph{unbranched regular covering} for the case
in which the three cell stabilizers meet the kernel trivially
(Definition~\ref{def:quotient-cover}). Their results
reduce the study of regular \(p\)-maps to extensions of \(p\)-groups by
small groups, but they do not determine which extensions satisfy the
additional M\"obius condition.

The purpose of this paper is to study the intersection of these two
theories. The prime-power condition on the number of vertices is global
and permutation-theoretic, whereas the M\"obius condition is local and
is encoded by a specific interaction between the central involution of
a vertex stabilizer and a transversal involution. Combining the two
conditions imposes substantially stronger restrictions than either
condition alone. We ask which extensions of this regular quotient satisfy the
M\"obius relation. Unlike the structural reduction to a regular quotient isomorphic to \(S_4\),
our classification determines the extensions together with their distinguished
generators: it is complete for abelian cores and for minimal nonabelian
cores, not for arbitrary nonabelian cores.
The distinction between an abstract group and its
distinguished generators is essential even at the smallest order for
which the \(3\)-core can be nonabelian.

Write \(\MM(G;r,t,\ell)\) for the map with automorphism group \(G\)
and distinguished involutions \(r,t,\ell\), as in
Definition~\ref{def:algebraic-map}. We work with regular quotients and
regular coverings in the broad sense of
Definition~\ref{def:quotient-cover}: branching is allowed, and a
regular covering is called unbranched only when the three cell
stabilizers meet the kernel trivially. A M\"obius regular \(3\)-map is called \emph{minimal} if
\(O_3(G)\) is nonabelian but \(O_3(G/N)\) is abelian for every
nontrivial normal subgroup \(N\) of \(G\); see
Definition~\ref{def:minimal-map}.

\begin{theorem}\label{thm:main}
Let \(\MM=\MM(G;r,t,\ell)\) be a M\"obius regular \(p\)-map of
valency at least four. Then \(p=3\), the map is nonnormal and
\(G/O_3(G)\cong S_4\).
\begin{enumerate}[label=\textup{(\alph*)}]
\item If \(O_3(G)\) is abelian, then \(\MM\cong\MM(\alpha,\beta)\)
for a unique pair of integers \(\alpha\ge0\) and \(\beta\ge1\).
These maps are defined in Remark~\ref{con:model-family}.
\item If \(O_3(G)\) is nonabelian, there exists \(N\unlhd G\) with
\(N\le O_3(G)\) such that \(\MM/N\) is minimal. For
\(O=O_3(G/N)\), we have \(O'\cong\Z_3^3\) and
\(O'\le\Phi(O)\le Z(O)\).
Up to isomorphism the minimal maps are \(\MM_*\) with \(O\cong B_0\),
the two maps \(\MM_{\zeta,\varepsilon}\) with \(O\cong B_\zeta\) and
\(\varepsilon=\pm1\) for each \(\zeta\ge1\), and \(\MM_{\mathrm{II}}\) with
\(O\cong\Z_3^6\rtimes\Z_3\), where a generator \(w\) of the cyclic
factor acts on \(\Z_3^6\) with three Jordan blocks of size two; that
is, \((w-1)^2=0\) and \([\Z_3^6,w]\) has order \(3^3\).
\end{enumerate}
The groups \(B_\zeta\) are defined in Section~\ref{sec:cores}.
Proposition~\ref{prop:minimal-nonabelian} classifies the minimal maps; its proof
supplies presentations with distinguished generators, and Remark~\ref{min-reg} lists
their invariants.
\end{theorem}

\begin{rem}\label{rem:exceptional-valency-two}
The only M\"obius regular map of valency two is the two-cycle in the
projective plane \cite{LiSiran2007}; we denote it by \(\MM^{\circ}\).
Indeed, valency two means that every vertex is incident with a single
doubled edge, so the underlying graph consists of two vertices joined
by two parallel edges. The doubled edge is a one-sided cycle, so its
regular neighbourhood has one boundary component; cellularity gives a
single face of length four. Thus the map has two vertices,
two edges and one face, and Euler characteristic one, so the surface
is the projective plane. In a nondegenerate regular map on this graph,
\(|G|=8\) and \(|r\ell|=4\); hence \(G=\langle r,\ell\rangle\cong
\mathbb D_8\). Since \(t\) commutes with \(r\) and \(\ell\), it is the
unique central involution \((r\ell)^2\), and \(\ell(rt)\ell=r\).
Equivalently,
\[
 G^{\circ}=\langle r,t,\ell\mid r^2=t^2=\ell^2=(t\ell)^2=(rt)^2=1,\
             \ell(rt)\ell=r\rangle .
\]
Eliminating \(t=(r\ell)^2\) gives the dihedral presentation with
\((r\ell)^4=1\), so \(G^{\circ}\cong\mathbb D_8\); all three generators are
distinct nontrivial involutions, \(|rt|=2\), \(|r\ell|=4\) and
\(|\langle r,t\rangle|=4\), giving two vertices. With \(c=rt\) in the
vertex stabilizer \(\langle r,t\rangle\cong\Z_2^2\) one has
\(c^\ell=ct\), and in particular \(c\notin Z(G^{\circ})\). For any such map
the relations above make \(G\) a quotient of \(G^{\circ}\cong\mathbb D_8\),
and every proper quotient of \(G^{\circ}\) kills or identifies one of the
generators \(r,t,\ell\), hence gives a degenerate map. Thus \(\MM^{\circ}\)
is the unique M\"obius regular \(2\)-map of valency two.
\end{rem}

\begin{coro}\label{small-order}
For each \(n\ge1\), there are exactly \(\lfloor(n+1)/2\rfloor\)
isomorphism classes of M\"obius regular maps on \(3^n\) vertices
with abelian \(3\)-core. They are the maps \(\MM(\alpha,\beta)\)
with \(2\alpha+\beta=n\). For \(n\le4\) these maps exhaust all
M\"obius regular \(3\)-maps on \(3^n\) vertices. For \(n=5\) there are
exactly two further maps,
\(\MM_{1,1}\) and \(\MM_{1,-1}\), giving five classes in all.
\end{coro}

\begin{center}
\begin{tabular}{rrrr}
\toprule
Vertices & Abelian core & Nonabelian core & Total\\
\midrule
3 & 1 & 0 & 1\\
9 & 1 & 0 & 1\\
27 & 2 & 0 & 2\\
81 & 2 & 0 & 2\\
243 & 3 & 2 & 5\\
\bottomrule
\end{tabular}
\end{center}

For \(n\ge6\) the total number of isomorphism classes is not known:
apart from the abelian-core family and the minimal maps with nonabelian
\(3\)-core classified in Theorem~\ref{thm:main}, Section~\ref{exam}
constructs further maps with nonabelian \(3\)-core beyond the minimal
regular quotients.

The proof first determines the abelian regular quotient. For minimal
maps, the commutator map induced on the Frattini quotient
\(O_3(G)/\Phi(O_3(G))\) then separates the two possible structures of
the \(3\)-core. We recover the generating triples from the vertex
rotation \(rt\). Section~\ref{exam} describes
how the class and derived length can grow beyond the minimal cases.
In particular, the truncated free associative algebra construction
realizes every positive derived length of the core while retaining the
signed permutation action required by the M\"obius relation.

The paper is organized as follows. Section~\ref{sec:preliminaries}
recalls the algebraic theory of regular maps, quotient maps and
(possibly branched) regular quotients, and presents the group-theoretic
results and the modular representation theory of \(S_4\) in
characteristic three that will be used repeatedly.
Section~\ref{sec:proofs} studies the automorphism groups of M\"obius
regular \(p\)-maps, rules out \(p=2\), and proves the main theorem and
its corollary; the exhaustiveness of the presentations and the
distinction of the isomorphism classes are proved in
Proposition~\ref{prop:minimal-nonabelian}. Finally,
Section~\ref{exam} gives two families of examples illustrating the
main result and formulates a further question.

\section{Preliminaries}\label{sec:preliminaries}
\subsection{Notation and terminology}\label{sec:notation}

Throughout, \(|G|\) and \(|g|\) denote the order of a finite group \(G\)
and the order of an element \(g\in G\), respectively; \(|G:H|\) is the
index of a subgroup \(H\) of \(G\). We write \(H\unlhd G\) when \(H\) is
normal in \(G\), and say that \(H\) is characteristic in \(G\) if every
automorphism of \(G\) preserves \(H\). For \(H\le G\), let
\[
 C_G(H)=\{g\in G\mid g^{-1}hg=h\text{ for all }h\in H\},\qquad
 N_G(H)=\{g\in G\mid H^g=H\},
\]
and let \(H_G=\bigcap_{g\in G}H^g\), where \(H^g=g^{-1}Hg\), be the
largest normal subgroup of \(G\) contained in \(H\); thus \(H\) is
core-free in \(G\) when \(H_G=1\). We write \(x^g=g^{-1}xg\). This is a
right action, so \((x^g)^h=x^{gh}\). For \(x,y\in G\), we use the commutator convention
\[
 [x,y]=x^{-1}y^{-1}xy,\qquad G'=[G,G],
\]
where \([H,K]\) denotes the subgroup generated by all commutators
\([h,k]\) with \(h\in H\) and \(k\in K\). We also use \(\Aut(G)\),
\(Z(G)\) and the Frattini subgroup
\[
 \Phi(G)=\bigcap_{M\ \mathrm{maximal}}M
\]
of \(G\), as well as the Fitting subgroup \(F(G)\), the product of all
nilpotent normal subgroups of \(G\). For a set of primes \(\pi\),
\(O_\pi(G)\) denotes the unique maximal normal \(\pi\)-subgroup of
\(G\), equivalently the subgroup generated by all normal
\(\pi\)-subgroups of \(G\); in particular \(O_p(G)\) is the largest
normal \(p\)-subgroup. The exponent \(\exp(G)\) is the least positive
integer \(r\) such that \(x^r=1\) for all \(x\in G\).

In \(A\rtimes H\) the normal factor is written first, and every element
has a unique expression \(ah\) with \(a\in A\) and \(h\in H\); see
Subsection~\ref{r-m} for the convention on conjugation. For a finite \(p\)-group
\(P\) and \(i\ge0\), we put
\[
 \mho^i(P)=\langle x^{p^i}\mid x\in P\rangle,\qquad
 \Omega_i(P)=\langle x\in P\mid x^{p^i}=1\rangle,
\]
write \(\Gamma_i(P)\) for the terms of the lower central series
(\(\Gamma_1(P)=P\) and \(\Gamma_{i+1}(P)=[\Gamma_i(P),P]\)) and
\(P^{(i)}\) for the terms of the derived series
(\(P^{(0)}=P\) and \(P^{(i+1)}=[P^{(i)},P^{(i)}]\)); the nilpotency
class \(\operatorname{cl}(P)\) is the least \(c\) with
\(\Gamma_{c+1}(P)=1\), and the derived length \(\operatorname{dl}(P)\)
is the least \(d\) with \(P^{(d)}=1\). For a
finite \(p\)-group \(P\) one has \(\Phi(P)=P'\mho^1(P)\), and a subset
of \(P\) generates \(P\) if and only if its image generates the
Frattini quotient \(P/\Phi(P)\) (the Burnside basis theorem).

We write \(\Z_n\) for a cyclic group of order \(n\) and
\(\mathbb D_{2n}\) for a dihedral group of order \(2n\). The symmetric
group of degree \(n\) is denoted by \(S_n\), and \(\F_q\) denotes the
finite field with \(q\) elements. Moreover, \(\GL(n,R)\) is the group
of invertible \(n\times n\) matrices over a ring \(R\); in particular,
\(\GL(3,\F_3)\) acts on column vectors of \(\F_3^3\).

Write \(k=\F_3\) throughout the representation-theoretic arguments.
We write \(\Z/m\Z\) for the residue ring modulo \(m\),
and \(\operatorname{Mat}_n(R)\) denotes the ring of square matrices.
For a group \(H\) acting on vector spaces, \(\Hom_H(U,V)\) denotes
the space of equivariant linear maps and \(\End_H(V)=\Hom_H(V,V)\);
\(\End(V)\) denotes all linear endomorphisms. We write \(V^*\) for
the dual space, \(I\) for an identity matrix, and \(B^{-T}=(B^{-1})^T\).
For an invariant subgroup or subspace \(X\), \(C_X(H)\) denotes its
fixed elements under \(H\). Bars denote images in the quotient specified
in the surrounding argument.

For a vector space \(V\) over a field, \(\Lambda^2V\) is the second
exterior power of \(V\), the quotient of \(V\otimes V\) by the subspace
spanned by the elements \(v\otimes v\) with \(v\in V\). The image of
\(u\otimes v\) is written \(u\wedge v\), so that \(v\wedge u=-u\wedge v\)
and every alternating bilinear map \(V\times V\to W\) factors uniquely
through \(\Lambda^2V\). For \(u,v\in\F_3^3\), let \(u\times v\) be the
cross product characterized by
\[
 \det(u,v,w)=\langle u\times v,w\rangle\qquad(w\in\F_3^3),
\]
where \(\langle-,-\rangle\) is the standard dot product. Under the
isomorphism \(\Lambda^2\F_3^3\to\F_3^3\) given by
\(u\wedge v\mapsto u\times v\), the identification
\(\Lambda^2V\cong V\) used in Subsection~\ref{sec:two-modules} is
realized by the cross product. Finally,
\[
 \SO(3,\F_3)=\{A\in\GL(3,\F_3)\mid A^TA=I,\ \det A=1\}
\]
is the special orthogonal group; equivalently, it is the subgroup of
\(\GL(3,\F_3)\) preserving the cross product. It has order \(24\)
(its elements are the signed permutation matrices of determinant one)
and coincides with the image \(\pi_2(S_4)\) of
Subsection~\ref{sec:two-modules}; see \eqref{eq:so-pi2}.

\subsection{Some known group-theoretic results}\label{sec:known-results}

We collect here the standard results used repeatedly in the later
proofs; we use the commutator convention
\([x,y]=x^{-1}y^{-1}xy\) throughout.

\begin{prop}[\cite{Huppert1979}, p.~333, Theorem~4.21(b)]
\label{prop:fitting-centralizer}
Let \(G\) be a solvable group. Then \(C_G(F(G))\le F(G)\).
\end{prop}

\begin{prop}[\cite{Isaacs2008}, p.~61, Lemma~2.17]
\label{prop:normalizer-lift}
Let \(N\unlhd G\), let \(p\) be a prime not dividing \(|N|\), and use
bars for images in \(\bar G=G/N\). If \(\bar P\) is a nontrivial
\(p\)-subgroup of \(\bar G\), then \(\bar P=PN/N\) for a \(p\)-subgroup
\(P\le G\), and
\[
 N_{\bar G}(\bar P)=\overline{N_G(P)} .
\]
\end{prop}

In particular, if \(K\) is a Sylow \(2\)-subgroup of a normal subgroup
\(KD\) with \(D\) a \(3\)-group, every lift of an element of
\(N_{\bar G}(\bar K)\) can be corrected by an element of \(DK\) so as to
normalize \(K\) itself; this is the form in which
Proposition~\ref{prop:normalizer-lift} is used in the proof of
Proposition~\ref{semi-prod}.

\subsection{Flags, generators and quotients}\label{r-m}

As fixed in Subsection~\ref{sec:notation}, in \(A\rtimes H\) the normal
factor \(A\) is written first, and conjugation gives the right action
\(x^g=g^{-1}xg\).

\begin{defi}\label{def:algebraic-map}
Let \(G\) be a finite group generated by \(r,t,\ell\), where
\(r^2=t^2=\ell^2=(t\ell)^2=1\). In the algebraic map
\(\MM(G;r,t,\ell)\), the flags are the elements of \(G\), and the
three adjacencies are left multiplication by \(r,t,\ell\).
Right multiplication gives the regular automorphism group.
The vertices, edges and faces are the right cosets of
\(\langle r,t\rangle,\langle t,\ell\rangle,\langle r,\ell\rangle\),
respectively; we write \(\mathcal V(\MM)\) for the set of vertices. The map is
\emph{nondegenerate} when the three generators
are distinct nontrivial involutions. We write the type of a map as
the ordered pair \((|rt|,|r\ell|)\), valency first.
\end{defi}

The involutions record the three ways of changing a base flag.
Conversely, the flag adjacencies determine the map. In particular,
isomorphisms preserve the types of adjacency.

\begin{lem}\label{lem:nondeg}
A regular map with at least two vertices and valency at least four is
nondegenerate.
\end{lem}
\begin{proof}
If \(r=t\), \(r=1\) or \(t=1\), the valency \(|rt|\) is at most two.
If \(r=\ell\), \(t=\ell\) or \(\ell=1\), then
\(G=\langle r,t,\ell\rangle=\langle r,t\rangle\), so the map has a
single vertex.
\end{proof}

\begin{lem}[\cite{LiSiran2007}, Lemma~5]\label{lem:map-isomorphism}
Two regular maps are isomorphic if and only if there is an isomorphism
of their groups taking the distinguished triple of the first to that
of the second, in the given order.
\end{lem}

\begin{defi}\label{def:quotient-cover}
For \(N\unlhd G\) the \emph{regular quotient} is
\(\MM/N=\MM(G/N;rN,tN,\ell N)\). Degenerate quotients are allowed.
Its projection is called a \emph{regular covering}; this term includes
branched coverings. The projection is an \emph{unbranched regular
covering} when \(N\) meets each of the three cell stabilizers trivially.
Otherwise it is a \emph{branched regular covering}: for a nondegenerate
quotient, a nontrivial intersection gives branching at the corresponding
cells. In particular, every quotient used below is a regular quotient
and hence a regular covering in this broad sense; we never assert that
it is unbranched unless the three intersection conditions are verified.
\end{defi}

\begin{lem}[\cite{LiSiran2007}, Proposition~7]\label{lem:mobius-criterion}
A nondegenerate regular map of even valency \(2k\) with at least
two vertices is M\"obius if and only if
\[
  c^\ell=ct,\qquad c=(rt)^k .
\]
\end{lem}

For a M\"obius map of valency at least four (nondegenerate by
Lemma~\ref{lem:nondeg}), let \(H_0=\langle r,t\rangle\) and
\(K=\langle c,t\rangle\cong\Z_2^2\). We will use the identity
\begin{equation}\label{eq:vertex-intersection}
 H_0\cap H_0^\ell=K .
\end{equation}
Indeed, \(K^\ell=K\). An element of the intersection centralizes
both \(c\) and \(c^\ell=ct\), and hence belongs to
\(C_{H_0}(t)=\langle c,t\rangle\) by the dihedral relations.
For any normal subgroup \(N\), the coset description gives
\begin{equation}\label{eq:vertex-index}
 |\mathcal V(\MM)|=[N:N\cap H_0]\,|\mathcal V(\MM/N)|.
\end{equation}
If the vertex counts agree, then \(N\le H_0\) and, by normality,
\(N\le H_0\cap H_0^\ell=K\). Thus every nontrivial odd-order
normal subgroup strictly decreases the vertex count, even when it
has nontrivial vertex stabilizers.

\begin{lem}\label{lem:odd-quotient}
Let \(N\unlhd G\) have odd order and let \(\MM(G;r,t,\ell)\)
be nondegenerate of valency \(2k\). The images of the generators are nontrivial,
and the M\"obius relation descends to the regular quotient. The converse
holds if no \(1\ne x\in N\) satisfies
\(x^\ell=x^c=x^{-1}\) and \(x^t=x\).
\end{lem}
\begin{proof}
Since \(N\) has odd order, none of the involutions
\(r,t,\ell,t\ell\) belongs to \(N\); hence none of
\(rN,tN,\ell N,tN\ell N\) is the identity. The even order of
\(rt\) also ensures \(rN\ne tN\). Put \(j=|\langle rt\rangle\cap N|\). The order of
\(rtN\) is \(2k/j\), and \(j\) is odd. As \(j\mid 2k\), we have
\(j\mid k\). Put \(a=(rt)^{k/j}\). Then \(a^2=(rt)^{2k/j}\in N\), so
writing \(j=2h+1\) gives \(a^j=a(a^2)^h\in aN\). Hence the image of
\(c=(rt)^k=a^j\) is
\[
 cN=aN=(rtN)^{k/j},
\]
and the relation \(c^\ell=ct\) descends to the quotient even if the
valency drops to two. Conversely, suppose that the quotient satisfies
\(\bar c^{\bar\ell}=\bar c\bar t\). Then \(c^\ell=xct\) for some
\(x\in N\). Conjugating this equality by \(\ell\) and by \(t\) gives
\(x^\ell=x^{-1}\) and \(x^t=x\). Since \(c\) and \(t\) commute and
\(x^t=x\), we have \((xct)^2=xx^{ct}=xx^c\). As \(xct=c^\ell\) is an
involution, \((xct)^2=1\), and therefore \(x^c=x^{-1}\). Thus
\(x^\ell=x^c=x^{-1}\) and \(x^t=x\); by hypothesis \(x=1\), so the
M\"obius relation holds in the original map.
\end{proof}

We record the parts of the structure theorem for regular \(p\)-maps
that will be used repeatedly.
\begin{lem}[\cite{DuTianLi2023}, Theorem~1.4]\label{lem:dtl}
Let \(\MM(G;r,t,\ell)\) be a regular \(p\)-map.
\begin{enumerate}[label=\textup{(\roman*)}]
\item If \(p\notin\{2,3\}\), then \(G\) has a normal Sylow
\(p\)-subgroup.
\item If \(p=3\) and \(G\) has no normal Sylow \(3\)-subgroup, then
\(G/O_3(G)\cong S_4\).
\item If \(p=2\) and \(G\) has no normal Sylow \(2\)-subgroup, then
\(G/O_2(G)\cong\Z_b\rtimes E\), where \(b\ge3\) is odd and
\(E\cong\Z_2\) or \(\Z_2^2\).
\end{enumerate}
\end{lem}

\subsection{The abelian-core family}\label{sec:family}
\begin{rem}\label{con:model-family}
For \(\beta\ge1\), put
\[
 H_\beta=\langle d,e,f\mid d^2=e^2=f^2=(ef)^2=(de)^4=1,\
          (df)^{3^\beta}=1,\ e^{df}=(ed)^2\rangle .
\]
Write \(c=(de)^2\), \(g=df\) and \(K_0=\langle e,c\rangle\).
Then \(c\) is central in \(\langle d,e\rangle\) and
\begin{equation}\label{eq:Kaction}
 e^d=ec,\qquad c^d=c,\qquad e^f=e,\qquad c^f=ec .
\end{equation}
For the last equality use \((ec)^f=e^{df}=c\).
Thus \(K_0\unlhd H_\beta\) has order at most four and the quotient
is generated by two involutions whose product has order dividing
\(3^\beta\). Conversely, take \(K_0\cong\Z_2^2\). The formulas
\eqref{eq:Kaction} give a homomorphism
\(\mathbb D_{2\cdot3^\beta}=\langle d,f\rangle\to\Aut(K_0)\):
the two induced transpositions on \(K_0\setminus\{1\}\) have product
of order three, so the dihedral relations are preserved. The
resulting semidirect product satisfies the presentation, with
\((de)^2=c\), so it attains the order bound. In particular
\[
 H_\beta=K_0\rtimes\langle d,f\rangle,\quad
 |H_\beta|=8\cdot3^\beta,\quad
 O_3(H_\beta)=\langle g^3\rangle,\quad
 H_\beta/\langle g^3\rangle\cong S_4 .
\]
Indeed, the kernel of the dihedral action is \(\langle g^3\rangle\),
and \(K_0\rtimes S_3\cong S_4\) has trivial \(3\)-core.

For \(\alpha\ge0\), let \(A=\langle x\rangle\times\langle y\rangle
\times\langle z\rangle\cong\Z_{3^\alpha}^3\). Define
\(G(\alpha,\beta)=A\rtimes H_\beta\) by the following conjugation rules.
\begin{equation}\label{eq:signed}
 \begin{array}{c|ccc}
  &x&y&z\\ \hline
 d&x^{-1}&z^{-1}&y^{-1}\\
 e&x^{-1}&y&z^{-1}\\
 f&z^{-1}&y^{-1}&x^{-1}
 \end{array}
\end{equation}
These signed permutations satisfy \eqref{eq:Kaction}, and \(g\)
cycles \(x,z,y\) in that order. Thus the action factors through
\(H_1\cong S_4\). Together with the relations of \(A\) and \(H_\beta\),
the table is a presentation of \(G(\alpha,\beta)\). We have
\[
 |G(\alpha,\beta)|=8\cdot3^{3\alpha+\beta},\qquad
 O_3(G(\alpha,\beta))=A\times\langle g^3\rangle
       \cong\Z_{3^\alpha}^3\times\Z_{3^{\beta-1}} .
\]
In particular \(G(0,\beta)=H_\beta\).

Set
\[
  \MM(\alpha,\beta)=\MM(G(\alpha,\beta);xd,e,f).
\]
The three generators are involutions. Since \(de\) fixes \(x\),
we have \((xde)^4=x^4\), from which we recover \(x\), then \(d\),
and finally all of \(A\) by conjugation. The rotation \(xde\)
has order \(4\cdot3^\alpha\) and its half-turn is \(c\).
Equation~\eqref{eq:Kaction} gives \(c^f=ce\), so the map is M\"obius.
Since \((xdf)^3=xyz\,g^3\) with the two factors in separate direct
factors of the \(3\)-core, we obtain
\begin{equation}\label{eq:abelian-count}
 \operatorname{type}\MM(\alpha,\beta)
   =(4\cdot3^\alpha,\,3^{\max\{\alpha+1,\beta\}}),
 \qquad |\mathcal V(\MM(\alpha,\beta))|=3^{2\alpha+\beta}.
\end{equation}
The case \(\alpha=0\) is the valency-four family of
\cite[Proposition~8]{LiSiran2007} restricted to maps whose vertex
count is a power of three. Its smallest member \(\MM(0,1)\) has
three vertices and type \((4,3)\): it is the triangle with doubled
edges in the projective plane (the antipodal quotient of the
octahedron), with Euler characteristic one.
For \(\alpha>0\), the regular quotient by the \(3\)-core lowers the valency
to four, illustrating the branching allowed in Definition~\ref{def:quotient-cover}.
\end{rem}

\subsection{Two modules for the symmetric group}\label{sec:two-modules}
\begin{rem}\label{rem:f3s4-modules}
For later use we record the modular representation theory of
\(S_4\) in characteristic three. An \(\F_3S_4\)-module is a vector
space over \(\F_3\) on which \(S_4\) acts by linear maps, that is, a
representation of \(S_4\) over \(\F_3\). A module is \emph{simple} if
it has no nonzero proper submodule, \emph{indecomposable} if it is not
a direct sum of two nonzero submodules, and \emph{uniserial} if its
submodules are linearly ordered by inclusion. Only the following elementary facts about these modules are needed.
Let \(V_4\) be the normal Klein four subgroup of \(S_4\). Its two
commuting involutions are simultaneously diagonalizable over \(\F_3\),
since their minimal polynomials divide \(X^2-1\), which has distinct
roots. Thus any module splits into four common eigenspaces, indexed
by the four characters \(\chi:V_4\to\{1,-1\}\). Conjugation by
\(S_4\) fixes the trivial character and permutes the other three
transitively. In particular, any module of dimension at most two
has trivial \(V_4\)-action. In a faithful three-dimensional module,
the three nontrivial eigenspaces must each have dimension one.
Such a module is simple, because any invariant subspace is a sum
of weight lines and these are permuted transitively.
There are at most two such modules up to isomorphism: the stabilizer
of a nontrivial character has order eight, and its action on the
corresponding line extends that character in at most two ways,
since the stabilizer modulo \(V_4\) has order two. The action on
one line determines the entire module: choose one nonzero vector
on that line and transport it to the other two lines by fixed coset
representatives of the stabilizer. The matrices in the resulting
basis are then determined by the character of the stabilizer.
The two explicit modules below realize both possibilities.

The group \(H_1=G(0,1)\cong S_4\) has distinguished generators
\(d,e,f\). In \(S_4\) put
\[
 r=(23),\qquad t=(12)(34),\qquad \ell=(34).
\]
These elements generate \(S_4\), and the assignment
\(d\mapsto r,\ e\mapsto t,\ f\mapsto\ell\) identifies
\(H_1\) with \(S_4\). The modules \(V^+\) and \(V^-\) give,
respectively, representations
\(\pi_1,\pi_2\colon S_4\to\GL(3,\F_3)\) which, in suitable bases, are
given by
\[
 \pi_1(r)=\begin{pmatrix}0&0&1\\0&1&0\\1&0&0\end{pmatrix},\quad
 \pi_1(t)=\begin{pmatrix}-1&0&0\\0&-1&0\\0&0&1\end{pmatrix},\quad
 \pi_1(\ell)=\begin{pmatrix}0&1&0\\1&0&0\\0&0&1\end{pmatrix},
\]
and
\[
 \pi_2(r)=\begin{pmatrix}-1&0&0\\0&0&-1\\0&-1&0\end{pmatrix},\quad
 \pi_2(t)=\begin{pmatrix}-1&0&0\\0&1&0\\0&0&-1\end{pmatrix},\quad
 \pi_2(\ell)=\begin{pmatrix}0&0&-1\\0&-1&0\\-1&0&0\end{pmatrix}.
\]
Let \(V=V^-=\F_3^3\) with the action \(\pi_2\) of \(H_1\cong S_4\).
In the basis \(x,y,z\), these are precisely the matrices obtained from
\eqref{eq:signed} in additive notation: conjugation by \(d,e,f\)
sends \(x,y,z\) as prescribed in that table. Write
\(V^+=V^-\otimes\sgn\), where \(\sgn\) denotes the sign
module (the one-dimensional module on which \(S_4\) acts by its sign
character). The subgroup \(V_4\) acts
on the coordinate lines by its three distinct nontrivial characters.
These lines are permuted transitively by \(g\). Every \(V_4\)-invariant subspace is a sum of its intersections
with these lines, so transitivity proves simplicity. A linear map
commuting with \(V_4\) is diagonal, and commuting also with \(g\)
forces its three diagonal entries to coincide. Hence
\(\End_{S_4}(V)=\F_3 I\). The matrices for \(V\) are orthogonal
of determinant one, so the cross product gives an equivariant
isomorphism \(\Lambda^2V\to V\). Every equivariant map from
\(\Lambda^2V\) to \(V\) is therefore a scalar multiple of this map.
The twist \(V^+\) is also simple; its determinant is the sign
character, whereas that of \(V^-\) is trivial.

Thus \(V^+\) and \(V^-\) are nonisomorphic simple modules of dimension three. The action on the three coordinate
lines induces \(S_3\), and the diagonal subgroup has order four.
Thus both signed permutation representations are faithful, and \(\pi_2\) has image the \(24\) signed permutation
matrices of determinant one. For column vectors, a matrix
\(B\in\GL(3,\F_3)\) satisfies
\[
 (Bu)\times(Bv)=\det(B)B^{-T}(u\times v).
\]
Consequently it preserves the cross product exactly when
\(B^TB=\det(B)I\). Taking determinants gives
\((\det B)^2=(\det B)^3\), and since \(\det B\ne0\) this forces
\(\det(B)=1\). An orthogonal column of norm one over \(\F_3\) has
exactly one nonzero entry, so a matrix in \(\GL(3,\F_3)\) satisfying
\(B^TB=I\) is a signed permutation matrix. Hence
\begin{equation}\label{eq:so-pi2}
 \pi_2(S_4)=\SO(3,\F_3),\qquad
 \Lambda^2 V\cong V,\qquad
 \Hom_{S_4}(\Lambda^2 V,V)=\F_3\cdot(u\wedge v\mapsto u\times v).
\end{equation}
For a right action the column matrix for \(h\) sends \(v\) to
\(v^{h^{-1}}\); for the three involutory generators
\(r,t,\ell\) this coincides with their images in \eqref{eq:signed}.
\end{rem}

\subsection{Three-generator groups of class two}\label{sec:cores}

We introduce a family of three-generator \(3\)-groups of nilpotency class two,
which arise as the \(3\)-cores of minimal M\"obius regular maps.
For \(\zeta\ge1\) we put \(s=3^\zeta\) and \(m=3s\); throughout this
subsection and in Proposition~\ref{prop:Bzeta-characterization}, \(s\) and
\(m\) have these meanings.

Let \(B_0\) be the group on \(\F_3^3\times\F_3^3\) with multiplication
\begin{equation}\label{eq:B-zero}
  (v,w)(v',w')=(v+v',w+w'+2v\times v').
\end{equation}
Bilinearity gives associativity. This group has exponent three, with
commutator \((0,v\times v')\), and its centre, derived subgroup and
Frattini subgroup all equal \(0\times\F_3^3\). It is the unique
three-generator group of class two and exponent three of order \(3^6\).
Indeed, in any such group every word can be rewritten (collected) as a
product of powers of the three generators and their three pairwise
commutators. This gives at most \(3^6\) words, and \eqref{eq:B-zero}
attains the bound.

For \(\zeta\ge1\), define \(B_\zeta\) on \((\Z/m\Z)^3\) by
\begin{equation}\label{eq:coord-mult}
 (i,j,k)(I,J,K)=(i+I-skJ,\ j+J+skI,\ k+K-sjI).
\end{equation}
The product has the form \(v+w+sF(v,w)\) with \(F\) bilinear. The terms
of first order in \(s\) agree in the two associations, and \(s^2=0\)
modulo \(m\); hence the multiplication is associative. The identity is
\(0\), and the inverse of \(v\) is \(-v+sF(v,v)\). For the coordinate
generators \(a_1,a_2,a_3\),
\begin{equation}\label{eq:comm-rel}
 [a_1,a_2]=a_3^s,\qquad [a_1,a_3]=a_2^{-s},\qquad
 [a_2,a_3]=a_1^s.
\end{equation}
In fact the commutator of \(v,w\) is \(s(v\times w)\) modulo \(m\),
and cubing sends \(v\) to \(3v\). Thus
\begin{equation}\label{eq:pres}
 B_\zeta=\langle a_1,a_2,a_3\mid a_j^m=1,\ [a_j^s,a_k]=1\
 (1\le j,k\le3),\ \text{and the relations \eqref{eq:comm-rel}}\rangle .
\end{equation}
To justify the presentation, note that the relations \([a_j^s,a_k]=1\)
and \eqref{eq:comm-rel} make every commutator of two generators equal to a power of
some \(a_j^s\), hence central. Collecting therefore gives at most
\(m^3\) normal forms \(a_1^i a_2^j a_3^k\). The coordinate realization attains this bound, so it is isomorphic to the presented group. We use the same notation \(B_\zeta\) for \(\zeta=0\), with
\(B_0\) as defined above.

\begin{prop}\label{prop:Bzeta-characterization}
For \(\zeta\ge1\), let \(P\) be a group of order \(m^3\) such that
\[
 Z(P)=\Phi(P)\cong\Z_s^3,\qquad P'\cong\Z_3^3,\qquad
 |x|=m\quad\text{for every }x\notin Z(P).
\]
Then \(P\cong B_\zeta\) if and only if the image of \(\Aut(P)\) on
\(P/\Phi(P)\) contains a conjugate of \(\pi_2(S_4)\). In that case
the image equals that conjugate, and the action lifts to a subgroup
of \(\Aut(P)\) isomorphic to \(S_4\).
\end{prop}

\begin{proof}
We first verify that \(B_\zeta\) has the stated properties. In the
coordinate realization \eqref{eq:coord-mult}, an element \(x=(i,j,k)\) is
central precisely when it commutes with \(a_1,a_2,a_3\). Since
\([x,a_l]=s(x\times e_l)\) modulo \(m\) up to sign, this is equivalent
to \(3\mid i,j,k\). Hence
\[
 Z(B_\zeta)=3(\Z/m\Z)^3.
\]
The commutator formula also gives
\(B_\zeta'=s(\Z/m\Z)^3\), while \(\mho^1(B_\zeta)=3(\Z/m\Z)^3\);
therefore
\[
 \Phi(B_\zeta)=B_\zeta'\mho^1(B_\zeta)=Z(B_\zeta).
\]
If some coordinate of \(x\) is prime to three, then \(x^s=sv\ne0\),
whereas \(x^m=1\); since \(m=3s\) is a power of three, this forces
\(|x|=m\). Thus \(B_\zeta\) satisfies all the hypotheses of the
proposition.

Now let \(P\) be any group satisfying these hypotheses, and put
\(V=P/\Phi(P)\). Since \(\Phi(P)=Z(P)\) and \(|P:Z(P)|=27\), the
quotient \(V\) is elementary abelian of order \(27\), and \(P\) has
class two with \(P'\le\Phi(P)=Z(P)\). Both \(P'\) and
\(\Omega_1(Z(P))\) have order \(27\), so
\[
 P'=\Omega_1(Z(P)).
\]
We claim that
\[
 \theta\colon V=P/\Phi(P)\longrightarrow P',\qquad
 x\Phi(P)\longmapsto x^s
\]
is a well-defined \(\Aut(P)\)-equivariant isomorphism. If
\(z\in\Phi(P)=Z(P)\), then \(z^s=1\), so \((xz)^s=x^s\) and the map is
well defined. Also \(x^3\in Z(P)\), whence
\(x^s=(x^3)^{s/3}\in\Omega_1(Z(P))=P'\). It is a homomorphism by the
class-two power formula: \(3\mid\binom{s}{2}\), \(P'\) has exponent
three, and therefore \((xy)^s=x^sy^s\). If \(x\Phi(P)\) lies in the
kernel, then \(x^s=1\). If \(x\notin\Phi(P)=Z(P)\), the hypothesis
gives \(|x|=m=3s\), contrary to \(x^s=1\). Thus \(x\in\Phi(P)\), the
kernel is trivial, and comparison of orders shows that \(\theta\) is
an isomorphism. Equivariance follows from
\[
 \theta(\varphi(x)\Phi(P))=\varphi(x)^s
   =\varphi(x^s)=\varphi(\theta(x\Phi(P)))
\]
for every \(\varphi\in\Aut(P)\).

After changing the basis of \(V\) we may assume that the image of
\(\Aut(P)\) in \(\GL(V)\) contains \(\pi_2(S_4)\). Via \(\theta\), the
commutator in \(P\) induces an alternating bilinear map
\[
 \Lambda^2V\longrightarrow V,\qquad
 (x\Phi(P))\wedge(y\Phi(P))\longmapsto [x,y].
\]
It is surjective because \(P'\) is generated by commutators and
\(\theta\) is an isomorphism. It is \(\pi_2(S_4)\)-equivariant by the
equivariance of \(\theta\). By \eqref{eq:so-pi2} the space
\(\Hom_{S_4}(\Lambda^2V,V)\) is one-dimensional and spanned by the
cross product, so this map is \(\lambda(u\wedge v\mapsto u\times v)\)
for some \(\lambda\in\F_3^\times\). Choose lifts \(a_1,a_2,a_3\in P\)
of a basis of \(V\). Then the commutator relations have the form
\([a_i,a_j]=a_k^{s\lambda}\), with the orientations of
\eqref{eq:comm-rel}. Replacing all three lifts by their inverses leaves
each fundamental commutator unchanged, since \(P\) has class two,
whereas \((a_j^{-1})^s=(a_j^s)^{-1}\). Thus this replacement changes
\(\lambda\) to \(-\lambda\). Choosing the lifts accordingly, we may
assume that \(\lambda=1\). They generate \(P\) by the Burnside basis
theorem and satisfy \eqref{eq:comm-rel} and \eqref{eq:pres}.
The resulting epimorphism \(B_\zeta\to P\) is an isomorphism by
comparison of orders.

Conversely, let \(\varphi\in\Aut(B_\zeta)\), and let \(A\) be its
induced matrix on \(B_\zeta/\Phi(B_\zeta)\). Since the parametrization
\(\theta\) above is \(\Aut(B_\zeta)\)-equivariant, \(A\) is at the
same time the matrix induced by \(\varphi\) on \(B_\zeta'\) in the
bases related by \(\theta\). Applying \(\varphi\) to
\eqref{eq:comm-rel} shows that \(A\) preserves the cross product, so
\(A\in\SO(3,\F_3)=\pi_2(S_4)\) by \eqref{eq:so-pi2}. Hence the image
of \(\Aut(B_\zeta)\) is contained in \(\pi_2(S_4)\).

For the reverse inclusion, let \(g\in\pi_2(S_4)\) be a signed
permutation matrix of determinant one. Relative to the basis
\(e_1,e_2,e_3\) of \(V\), write
\[
 g(e_j)=\delta_j e_{\rho(j)},\qquad
 \delta_j\in\{\pm1\},\quad \rho\in S_3.
\]
Define \(\varphi_g\colon B_\zeta\to B_\zeta\) by
\[
 a_j\longmapsto a_{\rho(j)}^{\delta_j}\qquad(1\le j\le3).
\]
The images have order \(m\) and central \(s\)-th powers; moreover
\(\varphi_g(a_j^s)=\varphi_g(a_j)^s\) and, since \(g\) preserves the
cross product, \(\varphi_g\) preserves the relations
\eqref{eq:comm-rel}. Hence \(\varphi_g\) is an endomorphism by von Dyck's theorem. Its images generate \(B_\zeta/\Phi(B_\zeta)\), and they
also generate \(\Phi(B_\zeta)\) from their cubes, so \(\varphi_g\) is
surjective and therefore an automorphism. Because \(\varphi_g\) sends
each generator to a signed power of a single generator, composition
involves no correction terms, and
\(\varphi_g\circ\varphi_h=\varphi_{gh}\). Thus
\(g\mapsto\varphi_g\) is an injective homomorphism, and the image of
\(\Aut(B_\zeta)\) equals \(\pi_2(S_4)\). This proves both the equality
and the lifting assertion.
\end{proof}

The freedom to invert the three lifts in this proof concerns the
abstract group. For a map we will instead use words fixed by the
distinguished triple, for which the sign can be an invariant.

\section{Classification}\label{sec:proofs}

\subsection{The prime and the regular quotient}\label{sec:prime-quotient}

Throughout this section, the valency is at least four. A \(p\)-map
has at least two vertices, so Lemma~\ref{lem:nondeg} shows that every
map considered here is nondegenerate; in particular
Lemmas~\ref{lem:mobius-criterion} and~\ref{lem:odd-quotient} apply.
Put \(H_0=\langle r,t\rangle\), \(c=(rt)^{|rt|/2}\) and
\(K=\langle c,t\rangle\). A useful consequence of the M\"obius
relation is
\begin{equation}\label{eq:t-derived}
 t=c^{-1}c^\ell=[c,\ell]\in G'.
\end{equation}

\begin{lem}\label{lem:prime-bound}
If \(p\) is odd, then a M\"obius regular \(p\)-map is nonnormal
and \(p=3\).
\end{lem}
\begin{proof}
Suppose \(P\) is a normal Sylow \(p\)-subgroup of \(G\).
Since \([G:H_0]\) is a power of \(p\), the index of \(PH_0\)
in \(G\) divides both a power of \(p\) and \([G:P]\).
Thus \(G=PH_0\). As \(c\in Z(H_0)\), its image in \(G/P\) is
central. Equation~\eqref{eq:t-derived} gives \(t\in P\), impossible
for an involution. The contrapositive of Lemma~\ref{lem:dtl}(i) then
gives \(p\in\{2,3\}\), hence \(p=3\).
\end{proof}

\begin{prop}\label{prop:unique-two-map}
There is no M\"obius regular \(2\)-map of valency at least four.
\end{prop}
\begin{proof}
Suppose first that \(P\unlhd G\) is a Sylow \(2\)-subgroup.
The quotient \(G/P\) has odd order and is generated by the images of
the involutions \(r,t,\ell\); hence \(G/P=1\) and \(G=P\) is a
\(2\)-group. By \eqref{eq:t-derived}, \(t\in G'\le\Phi(G)\). Thus the
elementary abelian group \(G/\Phi(G)\) is generated by the images of
\(r\) and \(\ell\) alone, so it has rank at most two. Its rank cannot
be one, for then \(G\) would be cyclic, whereas
\(H_0=\langle r,t\rangle\) is dihedral of order at least eight.
Hence \(G/\Phi(G)\cong\Z_2^2\), and the Burnside basis theorem gives
\(G=\langle r,\ell\rangle\).

A group generated by two involutions is dihedral, so
\(G\cong\mathbb D_{2^{e+1}}\) with \(e\ge2\). Its derived subgroup
\(G'=\langle(r\ell)^2\rangle\) is cyclic and has a unique involution,
namely \((r\ell)^{2^{e-1}}\), which is central in \(G\). Since \(t\in G'\)
is an involution, \(t=(r\ell)^{2^{e-1}}\in Z(G)\). Hence \(t\) commutes
with \(r\), so \(|rt|=2\), contrary to \(|rt|\ge4\).

Otherwise Lemma~\ref{lem:dtl}(iii) gives
\(\bar G=G/O_2(G)\cong\Z_b\rtimes E\), where \(b\ge3\) is odd
and \(E\cong\Z_2\) or \(\Z_2^2\). Thus \(\bar G'\) has odd order.
By \eqref{eq:t-derived} we have \(\bar t=1\), so the image of
\(H_0\) has order at most two. Its index \([\bar G:\bar H_0]\) is the
vertex count of the regular quotient \(\MM/O_2(G)\), hence a power of
two by \eqref{eq:vertex-index}. But this index equals
\(b\,|E|/|\bar H_0|\); since \(\bar H_0\) has order one or two and
\(|E|\) is a multiple of two, this integer is divisible by the odd
integer \(b\ge3\), a contradiction.
\end{proof}

\begin{lem}\label{lem:three-structure}
For a M\"obius regular \(3\)-map, put \(O=O_3(G)\). The regular
quotient by \(O\) is \(\MM(0,1)\). In particular
\(G/O\cong S_4\), the image of \(K\) is the normal Klein four
subgroup, and the images of \(rt,r\ell\) have orders four and
three, respectively.
\end{lem}
\begin{proof}
The group assertion follows from Lemma~\ref{lem:prime-bound}
and Lemma~\ref{lem:dtl}(ii). Use bars for images modulo
\(O\). The dihedral group \(\bar H_0\) has \(3\)-power index in
\(S_4\) and cannot be all of \(S_4\), so it has order eight and
\(\bar r\bar t\) is a four-cycle. Thus \(\bar c=(\bar r\bar t)^2\)
is a double transposition. By Lemma~\ref{lem:odd-quotient},
\(\bar c^{\bar\ell}=\bar c\bar t\), so
\(\bar t=\bar c^{-1}\bar c^{\bar\ell}\). This product is nontrivial,
since \(\bar c^{\bar\ell}=\bar c\) would give \(\bar t=1\); hence
\(\bar c\) and \(\bar c^{\bar\ell}\) are distinct double
transpositions. Their product is the third double transposition, so
\(\bar t\) is a double transposition and
\(\bar K=\langle\bar c,\bar t\rangle\) is the normal Klein four
subgroup of \(S_4\).

Conjugation by \(\bar r\) sends \(\bar r\bar t\) to \(\bar t\bar r\),
its inverse, so \(\bar r\) fixes \(\bar c\). As \(\bar r\bar t\) has
order four while every element of \(\bar K\) has order at most two,
\(\bar r\notin\bar K\); being an involution, \(\bar r\) is a
transposition. Likewise \(\bar c^{\bar\ell}=\bar c\bar t\ne\bar c\)
shows that \(\bar\ell\notin\bar K\), so \(\bar\ell\) is also a
transposition. Moreover \(\bar\ell\) fixes \(\bar t\), because
\[
 \bar t^{\bar\ell}
 =(\bar c^{-1})^{\bar\ell}(\bar c^{\bar\ell})^{\bar\ell}
 =(\bar c^{\bar\ell})^{-1}\bar c
 =(\bar c\bar t)^{-1}\bar c=\bar t .
\]
Thus \(\bar r\) and \(\bar\ell\) induce transpositions on
\(\bar K\setminus\{1\}\), fixing \(\bar c\) and \(\bar t\),
respectively; they are distinct since the first fixes \(\bar c\) and
the second does not. Their product maps to an element of order three
in \(\Aut(\bar K)\cong S_3\), so \(\bar r\bar\ell\) has order
divisible by three. Since \(S_4\) has no element of order six, this
order is three. Moreover, conjugation by \(\bar r\bar\ell\) sends
\(\bar t\) to \(\bar c\) (first \(\bar r\), then \(\bar\ell\):
\(\bar t\mapsto\bar c\bar t\mapsto\bar c\)), so
\(\bar t^{\bar r\bar\ell}=\bar c=(\bar t\bar r)^2\).
The triple therefore satisfies the presentation of \(H_1\) in
Remark~\ref{con:model-family}, with \(d,e,f\) mapping to
\(\bar r,\bar t,\bar\ell\). Equality of orders proves the assertion.
\end{proof}

In particular \(|rt|=4m_0\), where \(m_0=|(rt)^4|\) is a power
of three. Every quotient by a normal subgroup contained in \(O\)
still has \(\MM(0,1)\) as a quotient. Its valency is divisible by
four and its number of vertices is a positive power of three.
By Lemma~\ref{lem:odd-quotient} it is again a M\"obius regular
\(3\)-map.

For completeness, Appendix~\ref{app:supplementary} records two
module-theoretic restrictions which are not needed for the
classification below: if \(O_3(G)\cong\Z_3^3\), then
\(O_3(G)\cong V^-\) as a \(G/O_3(G)\)-module and \(N_G(K)\cong S_4\);
and \(O_3(G)\not\cong\Z_3^2\).

\subsection{Recovering the abelian family}

For the rest of this section let \(\MM(G;r,t,\ell)\) be a M\"obius
regular \(3\)-map and put \(O=O_3(G)\).

We fix the following standing notation once and for all; it is used
throughout this subsection and Subsection~\ref{sec:minimal-quotients}.
Put
\begin{equation}\label{eq:split-rotation}
\begin{gathered}
 u_1=(rt)^4,\qquad m_0=|u_1|,\qquad 4i\equiv1\pmod{m_0},\qquad
 a=u_1^i,\\
 d=a^{-1}r,\qquad e=t,\qquad f=\ell,\qquad g=df,\\
 u_2=u_1^{\ell r},\qquad u_3=u_1^{r\ell},\qquad
 Q=\langle u_1,u_2,u_3\rangle,\qquad D=O',\qquad T=QD .
\end{gathered}
\end{equation}
The element \(a\) is independent of the choice of \(i\). Both
\(r\) and \(t\) invert \(a\), so \(d^2=1\) and
\(a^d=a^{e}=a^{-1}\). Since \((1-4i)/m_0\) is odd,
\[
 (de)^2=(rt)^{2(1-4i)}=(rt)^{2m_0}=c .
\]
Thus \(d,e,f\) normalize \(K\) and act as in \eqref{eq:Kaction}.
By Lemma~\ref{lem:three-structure}, \(g\) has order \(3^\beta\)
for some \(\beta\ge1\). In fact
\begin{equation}\label{eq:complement}
 H^*:=\langle d,e,f\rangle=K\rtimes\langle d,f\rangle
       \cong H_\beta .
\end{equation}
Indeed, \(\langle d,f\rangle\) is dihedral of order
\(2\cdot3^\beta\) and its action on \(K\) has kernel
\(\langle g^3\rangle\). Its intersection with \(K\) lies in this
odd-order kernel and is therefore trivial. The relations and order
now identify the group with its distinguished triple. In particular
\(H^*\cap O=\langle g^3\rangle\).

\begin{prop}\label{prop:abelian-o3}
If \(O\) is abelian, the map is isomorphic to \(\MM(\alpha,\beta)\)
for a unique pair \(\alpha\ge0,\ \beta\ge1\).
\end{prop}
\begin{proof}
Since \(O\) is abelian, \(u_1\in O\), so \(m_0\) is a power of three;
write \(m_0=3^\alpha\). Put \(b=a^{g^{-1}}\), \(c_0=a^g\) and
\(A=\langle a,b,c_0\rangle\le O\). As \(g^3\in O\) centralizes \(a\),
conjugation by \(g\) cycles \(a,c_0,b\). Since \(dgd=g^{-1}\),
\(a^d=a^{-1}\), \(f=dg\), \(a^c=a\), and \(g\) cycles \(e,c,ce\),
the action on \(a,b,c_0\) is precisely \eqref{eq:signed}.
For example \(b^{e}=(a^{e^g})^{g^{-1}}=b\), whereas
\(c_0^{e}=(a^{ce})^g=c_0^{-1}\). Thus \(H^*\) normalizes \(A\)
and \(G=AH^*\), as \(r=ad\).

On \(a,b,c_0\), the signs of \(e\) are \((-,+,-)\) and those
of \(c\) are \((+,-,-)\). Multiplying \(a^u b^v c_0^w=1\) by its
\(e\)-conjugate gives \(b^{2v}=1\), hence \(b^v=1\).
Conjugating the remaining relation by \(c\) similarly gives
\(a^u=c_0^w=1\). The generators are conjugate, so \(A\cong\Z_{m_0}^3\).
The same signs give \(C_A(K)=1\), including when \(A=1\).
Since \(A\cap H^*\le H^*\cap O=\langle g^3\rangle\) centralizes \(K\),
we obtain \(G=A\rtimes H^*\). Also \(N_A(K)=C_A(K)\) because
\(A\unlhd G\) and \(A\cap K=1\), so \(N_G(K)=H^*\).

For completeness we indicate how the defining relations are verified
and the order bound is attained. Put \(c=(de)^2=(rt)^{2m_0}\) with
\(m_0=3^\alpha\) odd, and \(g=df\). We already have
\(d^2=e^2=f^2=1\), \((de)^4=1\) and \(|g|=3^\beta\). Since
\(c^\ell=ct\) by the M\"obius relation and \(t=e\), \(\ell=f\),
\[
 c=c^{f^2}=(c^f)^{f}=(ce)^{f}=c^{f}e^{f}=(ce)e^{f},
\]
so \(e^f=e\), that is, \(ef=fe\). Moreover
\(e^{d}=(de)^2e=ce\), and therefore
\[
 e^{df}=(e^{d})^{f}=(ce)^{f}=c^{f}e^{f}
 =(ce)e=c=(ed)^2 .
\]
Thus \(d,e,f\) satisfy the presentation of \(H_\beta\) in
Remark~\ref{con:model-family}, and von Dyck's theorem gives an
epimorphism \(H_\beta\twoheadrightarrow H^*\); comparison of orders
(\(|H^*|=8\cdot3^\beta\)) shows it is an isomorphism.

The assignment
\((x,y,z;d,e,f)\mapsto(a,b,c_0;d,e,f)\) in
Remark~\ref{con:model-family} respects every defining relation of
\(G(\alpha,\beta)\): on \(A\) it is the signed permutation table
\eqref{eq:signed}, and on the complement it is the calculation above.
Hence von Dyck's theorem gives an epimorphism
\(G(\alpha,\beta)\twoheadrightarrow G\) carrying \((xd,e,f)\) to
\((r,t,\ell)\). Both groups have order \(8\cdot3^{3\alpha+\beta}\),
by \eqref{eq:abelian-count} and the decomposition \(G=A\rtimes H^*\), so
this is an isomorphism.
By \eqref{eq:abelian-count}, the valency determines \(\alpha\)
and the vertex count then determines \(\beta\).
\end{proof}

\begin{prop}\label{semi-prod}
With the standing notation of \eqref{eq:split-rotation}, there are
integers \(\alpha,\gamma\ge0\) such that, with bars denoting images
modulo \(D\),
\[
 \bar G=\bar Q\rtimes\overline{N_G(K)},\qquad
 \bar O=\bar Q\times O_3(\overline{N_G(K)})
       \cong \Z_{3^\alpha}^3\times\Z_{3^\gamma}.
\]
The regular quotient is \(\MM(\alpha,\gamma+1)\), with
\(\bar Q\) its translation subgroup. Moreover,
\(O=\langle u_1,u_2,u_3,(r\ell)^3\rangle\) and
\(\overline{N_G(K)}=\bar H^*\), where \(H^*=\langle d,e,f\rangle\)
is as in \eqref{eq:complement}.
\end{prop}
\begin{proof}
Since \(G/O\cong S_4\), we have \(O_3(\bar G)=O/D\).

We first make the normality of \(\bar Q\) and the splitting explicit.
Because \(\bar O\) is abelian and the images of \(r,t,\ell\) in
\(\bar G/\bar O\cong S_4\) form the distinguished triple of
\(\MM(0,1)\) (Lemma~\ref{lem:three-structure}), we have
\(|\bar r\bar t|=4\), \(|\bar r\bar\ell|=3\), and modulo \(\bar O\) the
coset identities
\(t r\ell\equiv(rt)^2\ell r\) and
\(t r\ell r\ell\equiv(rt)^2t\) hold. Hence
\(\bar u_1=(\bar r\bar t)^4\in\bar O\), \((\bar r\bar\ell)^3\in\bar O\),
and a direct computation gives the three conjugation rules
\begin{equation}\label{eq:dagger}
 (\bar u_1^{\bar r},\bar u_2^{\bar r},\bar u_3^{\bar r})
   =(\bar u_1^{-1},\bar u_3^{-1},\bar u_2^{-1}),
\end{equation}
\begin{equation}\label{eq:ddagger}
 (\bar u_1^{\bar\ell},\bar u_2^{\bar\ell},\bar u_3^{\bar\ell})
   =(\bar u_3^{-1},\bar u_2^{-1},\bar u_1^{-1}),
\end{equation}
\begin{equation}\label{eq:tdagger}
 (\bar u_1^{\bar t},\bar u_2^{\bar t},\bar u_3^{\bar t})
   =(\bar u_1^{-1},\bar u_2,\bar u_3^{-1}).
\end{equation}
For example, the first entry of \eqref{eq:dagger} follows at once
from \(\bar t\bar r=(\bar r\bar t)^{-1}\):
\[
 \bar u_1^{\bar r}=\bar r^{-1}(\bar r\bar t)^4\bar r
 =(\bar r\bar t)^{-4}=\bar u_1^{-1}.
\]
The other entries follow similarly from the two coset identities.
In particular \(\bar r,\bar t,\bar\ell\) normalize \(\bar Q\), so
\(\bar Q\unlhd\bar G\). These identities also give
\((\bar u_1^{\bar c},\bar u_2^{\bar c},\bar u_3^{\bar c})
=(\bar u_1,\bar u_2^{-1},\bar u_3^{-1})\), since
\(\bar c=(\bar r\bar t)^{2m_0}=(\bar r\bar t)^2\) (as \(m_0=3^\alpha\) is
odd and \(|\bar r\bar t|=4\)) and conjugation by \((\bar r\bar t)^2\)
gives the displayed signs.

Apply Proposition~\ref{prop:abelian-o3} to this regular quotient.
In this realization the images of \(u_1,u_2,u_3\) are \(x^4,y^4,z^4\).
The normalizer of \(\bar K\) is the complement described in the preceding
proof. It equals \(\overline{N_G(K)}\) by
Proposition~\ref{prop:normalizer-lift}: indeed, each lift of an element
normalizing \(\bar K\) conjugates \(K\) to another Sylow \(2\)-subgroup
of \(KD\). For such a lift \(h\), choose \(v\in D\) and \(k\in K\)
with \(K^{hvk}=K\), using Sylow conjugacy in \(KD=DK\).
Then \(hv\) normalizes \(K\) and is still a lift of \(hD\).
To see that the product is semidirect, let
\(\bar x=\bar u_1^i\bar u_2^j\bar u_3^k\in N_{\bar Q}(\bar K)\).
Since \([\bar Q\cap\overline{N_G(K)},\bar K]\le\bar Q\cap\bar K=1\),
the element \(\bar x\) is fixed by \(\bar t\) and by \(\bar c\).
Using \eqref{eq:tdagger} and the \(\bar c\)-conjugate above,
the equality \(\bar x^{\bar t}=\bar x\) gives
\((\bar u_1^i\bar u_3^k)^2=1\), so \(\bar x=\bar u_2^j\); then
\(\bar x^{\bar c}=\bar x\) gives \(\bar u_2^{2j}=1\), hence
\(\bar x=1\). Thus \(N_{\bar Q}(\bar K)=1\).
The direct product
description follows from Remark~\ref{con:model-family}, with
\(\gamma+1\) the second parameter of the quotient.

Finally put \(\hat G=\bar G/\bar Q\). Then \(|\hat r\hat t|=4\), so
\(\hat K=\langle\hat c,\hat t\rangle\cong\Z_2^2\) is normal in
\(\hat G\) and \(\hat G=\hat K\rtimes\langle\hat r,\hat\ell\rangle\).
The two generators of \(\langle\hat r,\hat\ell\rangle\) induce distinct
transpositions on \(\hat K\setminus\{1\}\), so the kernel of this
action is \(\langle(\hat r\hat\ell)^3\rangle\), and
\[
 C_{\hat G}(\hat K)=\hat K\times\langle(\hat r\hat\ell)^3\rangle .
\]
The subgroups \(O_3(\hat G)\) and \(\hat K\) have coprime orders and
centralize one another, while \(\langle(\hat r\hat\ell)^3\rangle\) is
normal in \(\langle\hat r,\hat\ell\rangle\) and centralizes
\(\hat K\); consequently
\(O_3(\hat G)=\langle(\hat r\hat\ell)^3\rangle\). Lifting back, the
image of \((r\ell)^3\) modulo \(\bar Q\) generates the cyclic factor
of \(\bar O/\bar Q\). The four words thus generate \(O\) modulo
\(D\le\Phi(O)\), and hence generate \(O\).

Finally, \(d,e,f\) normalize \(K\), so \(\bar H^*\le\overline{N_G(K)}\).
Moreover \(\bar H^*\) maps onto \(\bar G/\bar O\cong S_4\), and
\(\bar g^3=(\bar d\bar f)^3\in\bar H^*\cap\bar O\) has the same image
modulo \(\bar Q\) as \((r\ell)^3\), so it generates the cyclic factor
of \(\bar O/\bar Q\), which is \(O_3(\overline{N_G(K)})\). Hence
\(\bar H^*\) maps onto \(\overline{N_G(K)}\), and comparison of orders
gives \(\bar H^*=\overline{N_G(K)}\).
\end{proof}

\begin{rem}\label{rem:gamma-notation}
\textbf{Notation.} Throughout Section~\ref{sec:proofs} we use
\(\gamma\) for the structural parameter defined by
\(3^\gamma=|O_3(\overline{N_G(K)})|\), so that
Proposition~\ref{semi-prod} reads
\(\bar O\cong\Z_{3^\alpha}^3\times\Z_{3^\gamma}\) with
\(\alpha,\gamma\ge0\). It must not be confused with the parameter
\(\beta\) of the family \(\MM(\alpha,\beta)\) of
Remark~\ref{con:model-family}: when \(O\) is abelian,
Proposition~\ref{prop:abelian-o3} gives \(\MM\cong\MM(\alpha,\beta)\)
with \(\beta=\gamma+1\). Thus \(\beta\ge1\) there, whereas
\(\gamma\ge0\) in the structural statements. The sign
\(\varepsilon\) used in the proof of
Proposition~\ref{prop:minimal-nonabelian} is unrelated to \(\gamma\).
The lower central series terms are written \(\Gamma_i(P)\)
(Subsection~\ref{sec:notation}), so the symbol \(\gamma\) is reserved
for the parameter above.
\end{rem}

\subsection{Minimal quotients with nonabelian core}\label{sec:minimal-quotients}
\begin{defi}\label{def:minimal-map}
Let \(\mathcal S\) be the class of M\"obius regular \(3\)-maps
with nonabelian \(3\)-core. A member is \emph{minimal} if
\(O_3(G/N)\) is abelian for every \(1\ne N\unlhd G\).
\end{defi}
This is a group-theoretic minimality condition: it concerns all
nontrivial normal subgroups, not only kernels of regular map quotients
that remain in the original class. Lemma~\ref{reg-mini} establishes
existence with this stronger condition, even though the kernel used
to construct the minimal quotient is contained in the original core.

\begin{lem}\label{lem:quotient-closed-abelian}
Every regular quotient of \(G(\alpha,\beta)\) has abelian \(3\)-core.
\end{lem}
\begin{proof}
Let \(A\) and \(O=O_3(G)\) be as in Remark~\ref{con:model-family},
and let \(J\unlhd G\). If \(J\le O\), then \(O_3(G/J)=O/J\).
Otherwise \(JO/O\) contains the normal Klein four group of \(S_4\)
(all nontrivial normal subgroups of \(S_4\) contain \(V_4\)).
The action on \(A\) factors through \(G/O\) since \(O\) is abelian.
Each of \(x,y,z\) is inverted by some element of this Klein four
group. Their orders are odd, so \([A,J]=A\) and \(A\le J\).
The regular quotient \(G/J\) is then a quotient of \(H_\beta\), whose Sylow
\(3\)-subgroups are cyclic. Its \(3\)-core is therefore cyclic.
\end{proof}

\begin{lem}\label{reg-mini}
Every member of \(\mathcal S\) has a minimal regular quotient with
kernel contained in \(O=O_3(G)\).
\end{lem}
\begin{proof}
Choose \(N\) maximal by inclusion in
\(\{J\unlhd G\mid J\le O,\ O'\nleq J\}\), which contains \(1\).
The regular quotient by \(N\) is a M\"obius regular
\(3\)-map with nonabelian \(3\)-core \(O/N\). The group
\(G/(NO')\) has abelian \(3\)-core \(O/(NO')\), so it is isomorphic
to \(G(\alpha,\beta)\) by Proposition~\ref{prop:abelian-o3}.
Here \(\alpha\ge1\), since the abelianization of a nonabelian
finite \(3\)-group cannot be cyclic.

Let \(N<J\unlhd G\). If \(J\cap O=N\), then \([J,O]\le J\cap O=N\),
so \(J/N\) centralizes \(O/N\), whereas its nontrivial image in
\(G/O\cong S_4\) contains the normal Klein four group (as in the proof
of Lemma~\ref{lem:quotient-closed-abelian}). This group acts
nontrivially on the translation factor of \(O/(NO')\), a contradiction.
Hence \(J\cap O>N\), and maximality gives \(NO'\le J\).
Lemma~\ref{lem:quotient-closed-abelian} applied to \(G/(NO')\)
now shows that \(O_3(G/J)\) is abelian.
Finally, the vertex count does not increase under a regular quotient:
\begin{equation}\label{eq:vertex-monotone}
 |\mathcal V(\MM/N)|=[G:N\langle r,t\rangle]\le[G:\langle r,t\rangle]=|\mathcal V(\MM)| ,
\end{equation}
a fact used in the proof of Corollary~\ref{small-order}.
\end{proof}

\begin{prop}\label{prop:minimal-nonabelian}
Up to isomorphism the minimal maps in \(\mathcal S\) are precisely
the following, with \(O=O_3(G)\) and \(H=N_G(K)\).
\begin{enumerate}
\item One map \(\MM_*\) with \(O\cong B_0\) and \(H\cong S_4\).
\item For every \(\zeta\ge1\), two maps \(\MM_{\zeta,\varepsilon}\),
\(\varepsilon=\pm1\), with \(O\cong B_\zeta\) and \(H\cong S_4\).
\item One map \(\MM_{\mathrm{II}}\) with \(O\cong\Z_3^6\rtimes\Z_3\) and
\(H\cong G(0,2)\).
\end{enumerate}
\end{prop}

We first determine the possible groups and then recover the distinguished
generators. The two parts of the argument use different information
from the same abelian quotient.

\begin{lem}\label{lem:O3-1}
Let \(\MM(G;r,t,\ell)\) be minimal in \(\mathcal S\). Use the standing
notation of \eqref{eq:split-rotation} and put \(H=N_G(K)\), where
\(K=\langle c,t\rangle\) is as in Subsection~\ref{sec:prime-quotient}.
Then \(D\) is elementary abelian and is contained in every nontrivial
normal subgroup of \(G\). Moreover,
\[
 D\le\Phi(O)\le Z(O),\qquad T\unlhd G,\qquad
 G=TH,\qquad T\cap H=C_D(K).
\]
\end{lem}

\begin{proof}
Let \(1\ne N\unlhd G\). Then \(ON/N\) is a subgroup of
\(O_3(G/N)\), so it is abelian by minimality. Hence
\(D=O'\le O\cap N\le N\). In particular, \(D\ne1\), because \(O\) is
nonabelian, and \(D\) is a minimal normal subgroup of \(G\). Since
\(D\unlhd O\) and \(O\) is a finite \(3\)-group, \(D\cap Z(O)\ne1\).
Thus \(D\cap Z(O)\) is a nontrivial normal subgroup of \(G\) contained
in \(D\), and minimality gives \(D\le Z(O)\). The subgroup
\(\Omega_1(D)\) is nontrivial and characteristic in \(D\), hence
normal in \(G\); the same argument gives \(\Omega_1(D)=D\), so
\(\exp(D)=3\).

Since \(D\le Z(O)\), \(O\) has class at most two. For \(x,y\in O\),
\[
 [x^3,y]=[x,y]^3=1,\qquad
 (xy)^3=x^3y^3[y,x]^3=x^3y^3,
\]
because \([x,y]\in D\) has exponent three. Hence \(x^3\in Z(O)\) for
all \(x\in O\), and \(\Phi(O)=D\mho^1(O)\le Z(O)\); the displayed
identity also shows that the cube map is a homomorphism on \(O\).
Proposition~\ref{semi-prod} gives \(T\unlhd G\), \(G=TH\) and
\(T\cap H=D\cap H\). Finally,
\[
 [D\cap H,K]\le D\cap K=1,
\]
since \(D\cap H\unlhd H\), \(K\le H\), and \(D\cap K=1\) as \(D\) is a
\(3\)-group while \(K\) is a \(2\)-group. Thus \(D\cap H\) centralizes
\(K\), so \(D\cap H\le C_D(K)\); conversely \(C_D(K)\le N_G(K)=H\),
and therefore \(D\cap H=C_D(K)\).
\end{proof}

\begin{lem}\label{lem:O3-2}
With the notation of Lemma~\ref{lem:O3-1}, we have
\(D\cong\Z_3^3\), \(G=T\rtimes H\), and
\(H=N_G(K)=H^*=\langle d,e,f\rangle\); in particular \(H\) is
core-free in \(G\).
\end{lem}

\begin{proof}
Use bars for images modulo \(D\).
Since \(G/O\cong S_4\) by Lemma~\ref{lem:three-structure},
\(O_3(\bar G)=\bar O\). The quotient by \(D\) is a M\"obius
regular \(3\)-map by Lemma~\ref{lem:odd-quotient}, as its further
quotient by \(\bar O\) has valency four and has three vertices.
By Propositions~\ref{prop:abelian-o3} and~\ref{semi-prod} the regular
quotient is \(\MM(\alpha,\gamma+1)\). In the notation of
Remark~\ref{con:model-family} we have
\[
 \bar T=\langle x,y,z\rangle\cong\Z_{3^\alpha}^3,\qquad
 \bar H^*=\langle \bar d,\bar e,\bar f\rangle\cong G(0,\gamma+1).
\]
Indeed, the three defining generators of \(Q\) map to
\(x^4,y^4,z^4\), respectively. Since \(d,e,f\) normalize \(K\),
the subgroup \(\bar H^*\) is contained in \(\overline{N_G(K)}\).
By the proof of Proposition~\ref{semi-prod},
\(\overline{N_G(K)}=\bar H^*\), hence also
\(N_{\bar G}(\bar K)=\bar H^*\). The identification
\(\bar H^*\cong G(0,\gamma+1)\) gives
\(O_3(\bar H^*)=\langle\bar g^3\rangle\cong\Z_{3^\gamma}\), and
\[
 \bar O=\bar T\times\langle\bar g^3\rangle
       \cong\bar T\times\Z_{3^\gamma},
\]
with both factors invariant under \(\bar G\).

Let \(V=V^-\) be the module given by \(\pi_2\), and let \(\sgn\)
denote the sign module of \(S_4\) over \(\F_3\). We have
\(\alpha\ge1\), since otherwise \(O/D\), and hence \(O/\Phi(O)\),
would be cyclic, so \(O\) itself would be cyclic by the Burnside basis
theorem. As \(D\le\Phi(O)\), the
action of \(G/O\) on \(X=O/\Phi(O)\) is given by
\[
 X\cong\bar O/\Phi(\bar O)=Y\oplus U,\qquad
 Y=\bar T/\Phi(\bar T)\cong V,
\]
\[
 U\cong
 \begin{cases}
  0 & \text{if }\gamma=0,\\
  \sgn & \text{if }\gamma\ge1.
 \end{cases}
\]
Here \(U\) comes from \(\langle\bar g^3\rangle=\langle(\bar d\bar f)^3\rangle\),
on which \(\bar d,\bar f\) act by inversion and \(\bar e\) acts trivially.
By Remark~\ref{rem:f3s4-modules}, \(V\) and \(V^+=V\otimes\sgn\) are nonisomorphic simple modules and \(\Lambda^2V\cong V\).

By Lemma~\ref{lem:O3-1}, \(D\) is a simple \(\F_3 S_4\)-module
and the commutator induces a surjective \(S_4\)-homomorphism
\[
 \kappa\colon\Lambda^2X=\Lambda^2Y\oplus(Y\otimes U)
 \longrightarrow D,\qquad
 (x\Phi(O))\wedge(y\Phi(O))\longmapsto[x,y].
\]
The restriction of \(\kappa\) to each simple summand is either zero
or an isomorphism onto \(D\). Surjectivity ensures that at least one
restriction is nonzero, and inequivalence ensures that at most one is
nonzero. This uses the displayed direct sum, not semisimplicity of the
category of \(\F_3 S_4\)-modules (the characteristic divides \(|S_4|\)). Both \(V\)
and \(V^+\) have dimension three and have no nonzero
\(K\)-fixed vector, as \(K\) maps onto the normal Klein four
subgroup of \(S_4\). Thus \(|D|=27\) and \(T\cap H=C_D(K)=1\).
Every nontrivial normal subgroup of \(G\) contains \(D\), so
\(H\) is core-free.
Finally, \(D\cap H=C_D(K)=1\), so \(H\) maps isomorphically onto
\(\overline{N_G(K)}=\bar H^*\). Since \(H^*\le H\) also maps
isomorphically onto \(\bar H^*\), it follows that
\(H=H^*=\langle d,e,f\rangle\).
\end{proof}

\begin{lem}\label{lem:minimal-power-map}
With the notation and hypotheses of Lemmas~\ref{lem:O3-1} and
\ref{lem:O3-2}, put \(q=3^\alpha\). The power map
\(\rho:T/(D\mho^1(T))\to D\), induced by \(x\mapsto x^q\),
is an \(S_4\)-homomorphism. If it is zero, then \(\alpha=1\);
otherwise it is an isomorphism.
\end{lem}
\begin{proof}
Write \(q=3^\alpha\) and \(Y=T/(D\mho^1(T))\cong V\). Since \(T/D\)
has exponent \(q\) and \(D\) has exponent three, \(x^q\in D\) for
every \(x\in T\). The power map
\[
 \rho\colon Y\longrightarrow D,\qquad
 xD\mho^1(T)\longmapsto x^q
\]
is well defined: it kills \(D\), and if \(x=t^3\in\mho^1(T)\), then
\((t^3)^q=t^{3q}=1\) because \(t^q\in D\) and \(D^3=1\). It is a
homomorphism by the class-two power formula
\[
 (xy)^q=x^qy^q[y,x]^{\binom{q}{2}},
\]
where \([y,x]\in D\) has order dividing three and
\(3\mid\binom{q}{2}\). It commutes with conjugation, and \(O\) acts
trivially on both \(Y\) and \(D\); hence \(\rho\) is an
\(S_4\)-homomorphism.

As \(Y\cong V\) and \(D\) are simple, a nonzero \(\rho\) is an
isomorphism. By definition, \(\rho=0\) means \(x^q=1\) for every
\(x\in T\). Suppose that \(\rho=0\) and, for contradiction, that
\(\alpha\ge2\). Put
\[
 P:=\mho^{\alpha-1}(T)=\langle x^{q/3}\mid x\in T\rangle .
\]
Taking \(q/3\)-th powers induces a well-defined homomorphism
\[
 \varphi\colon Y\longrightarrow P,\qquad
 xD\mho^1(T)\longmapsto x^{q/3}.
\]
Indeed, \(3\mid q/3\); the map kills \(D\) because \(D\) has exponent
three, and kills \(\mho^1(T)\) because \((t^3)^{q/3}=t^q=1\). It is a
homomorphism by the same class-two formula, since
\(3\mid\binom{q/3}{2}\) and \([y,x]^3=1\). By construction,
\(\varphi\) is surjective onto the subgroup generated by all
\(x^{q/3}\). Hence \(|P|\le|Y|=27\). On the other hand, the image of
\(P\) in \(T/D\cong\Z_q^3\) is the subgroup of \((q/3)\)-th powers,
which has order \(3^3=27\). Thus \(|P|=27\) and \(P\cap D=1\).
Now \(P\) is characteristic in \(T\unlhd G\), hence nontrivial and
normal in \(G\), contradicting Lemma~\ref{lem:O3-1}, according to
which every nontrivial normal subgroup of \(G\) contains \(D\).
Therefore \(\alpha=1\) when \(\rho=0\).
\end{proof}

\begin{prop}\label{prop:O3-3}
With the notation of Lemma~\ref{lem:O3-1}, exactly one of the
following holds.
\begin{enumerate}
\item \(O=T=Q\cong B_\zeta\) for some \(\zeta\ge0\), and \(H\cong S_4\).
\item \(T\cong\Z_3^6\), \(O=T\rtimes O_3(H)\) and
      \(H\cong G(0,2)\), with \(O_3(H)\cong\Z_3\).
\end{enumerate}
In both cases \(H\) is core-free in \(G\).
\end{prop}

\begin{proof}
Retain the notation of the preceding proof. By
Lemma~\ref{lem:O3-2} and its proof, \(H\cap D=C_D(K)=1\) and
\(H=H^*=\langle d,e,f\rangle\). Hence \(H\) maps isomorphically onto
\(\bar H^*\), and we have
\[
 H\cong G(0,\gamma+1),\qquad W:=O_3(H)\cong\Z_{3^\gamma}.
\]
Since \(T\) is a normal \(3\)-subgroup and \(G/T\cong H\), we have \(O=T\rtimes W\). In particular
\(\mho^1(W)\) is characteristic in \(W\), hence normal in \(H\), and it
lies in \(\mho^1(O)\le\Phi(O)\le Z(O)\). Thus it is centralized by
\(T\) and normalized by \(H\), so it is normal in \(G=TH\). Being also
contained in the core-free subgroup \(H\), it must be trivial; hence
\(\gamma\le1\).

The two summands in the domain of \(\kappa\) have images \(T'\) and
\([T,W]\), respectively. If \(T'\ne1\), then \(T'=D\cong V\)
and \([T,W]=1\). In this case \(W\unlhd G\), so \(W=1\). Also
\(D=T'\le\Phi(T)\) and \(T=QD\), whence \(T=Q\). If \(T'=1\), then
\([T,W]=D\cong V^+\). In particular \(W\ne1\), so \(\gamma=1\).

Put \(q=3^\alpha\) and let \(\rho\) be the power map of
Lemma~\ref{lem:minimal-power-map}. Its conclusions apply in both cases.

If \(T\) is abelian, then \(D\cong V^+\), whereas the source
of \(\rho\) is \(Y\cong V\). These are nonisomorphic simple modules,
so \(\rho=0\). Lemma~\ref{lem:minimal-power-map} then
gives \(\alpha=1\), and \(\rho=0\) means that \(T\) has exponent three.
Since \(|T|=|T/D|\,|D|=3^3\cdot3^3=3^6\), we obtain
\(T\cong\Z_3^6\), giving (ii).

Suppose finally that \(T\) is nonabelian. Then \(T'=D\), \(W=1\),
\(Y=T/\Phi(T)\), and \(\Phi(T)=D\mho^1(T)\le Z(T)\). Since \(T\) is
nonabelian, \(Z(T)\) is a proper characteristic subgroup of \(T\).
If \(Z(T)>\Phi(T)\), then \(Z(T)/\Phi(T)\) would be a nonzero proper
\(S_4\)-submodule of the simple module \(Y\), a contradiction; hence
\(Z(T)=\Phi(T)\).

If \(\rho=0\), then \(\alpha=1\), so \(q=3\), \(|T|=3^6\), \(T\) has
exponent three and \(Z(T)=\Phi(T)=D\). Thus \(T\) is a class-two group
of exponent three and order \(3^6\) with centre of order \(3^3\);
by the uniqueness of \(B_0\), \(T\cong B_0\).

Otherwise \(\rho\) is an isomorphism. Choose lifts \(a_1,a_2,a_3\) of a
basis of \(Y\). The elements \(a_i^q\) form a basis of \(D\). Since \(T\)
has class two and \(D\) has exponent three, the formula
\((xy)^3=x^3y^3\) shows that \(\mho^1(T)\) is generated by the
central cubes \(a_i^3\). Their \((q/3)\)-th powers are \(a_i^q\), so
they also generate \(D\); hence
\(\Phi(T)=D\mho^1(T)=\langle a_1^3,a_2^3,a_3^3\rangle\).
Their orders divide \(q\), and
\[
 |\Phi(T)|=|T|/27=q^3,
\]
so \(\Phi(T)\cong\Z_q^3\). Every element outside \(\Phi(T)\) has
order \(3q\) by the injectivity of \(\rho\). Finally, the action of
\(H\) on \(Y\) is the representation \(\pi_2(S_4)\) in a suitable basis,
as recorded in the proof of Lemma~\ref{lem:O3-2}. Thus \(T\) satisfies
all four hypotheses of Proposition~\ref{prop:Bzeta-characterization} with
\(\zeta=\alpha\), giving \(T\cong B_\alpha\). This proves (i).
\end{proof}

\begin{proof}[Proof of Proposition~\ref{prop:minimal-nonabelian}]
\stephead{Step 1: Recovery of the complement and the distinguished generators.}
Let the map be minimal and use the standing notation of
\eqref{eq:split-rotation}. By Lemmas~\ref{lem:O3-1}, \ref{lem:O3-2} and
Proposition~\ref{prop:O3-3}, we have
\[
 G=T\rtimes H,\qquad H=N_G(K)=H^*=\langle d,e,f\rangle,\qquad
 D\cong\Z_3^3,\qquad D\le\Phi(O)\le Z(O),
\]
and either Case (i) or Case (ii) of Proposition~\ref{prop:O3-3}
holds. Here \(|H|=8\cdot3^\beta\), where \(\beta=1,2\) in Cases (i)
and (ii), respectively. Recall from \eqref{eq:complement} that
\(H^*=\langle d,e,f\rangle\cong H_\beta=G(0,\beta)\) with
\(|g|=3^\beta\); since \(H=H^*\), this identifies the complement,
together with its distinguished triple \((d,e,f)\), with
\(G(0,\beta)\).

For the presentations below, take \(i=1\) when \(m_0=3\), so that
\(a=u_1\). Put \(\tau=(rt)^{2m_0}\); then \(a,d,e,f,g,\tau\) are words
in \(r,t,\ell\). All three presentations on \(r,t,\ell\) will include
the relations
\[
 \mathcal R(m_0,\beta)\colon\quad
 r^2=t^2=\ell^2=(t\ell)^2=(rt)^{4m_0}=g^{3^\beta}=1,\qquad
 \tau^\ell=\tau t.
\]
Even in an abstract group satisfying only these relations, the same
calculation gives \((dt)^2=\tau\) and \(t^{d\ell}=\tau=(td)^2\).
Thus \(\langle d,t,\ell\rangle\) is a quotient of \(G(0,\beta)\).
Also, directly from the words,
\[
 (u_1^r,u_2^r,u_3^r)=(u_1^{-1},u_3^{-1},u_2^{-1}),\qquad
 u_1^t=u_1^{-1},\quad u_1^\ell=u_3^{-1},\quad u_3^\ell=u_1^{-1}.
\]

\stephead{Step 2: Case (i), the groups \(B_\zeta\).}
Here \(O=T=Q\cong B_\zeta\). Since \(u_1,u_2,u_3\) generate \(T\) and
\(|T/\Phi(T)|=27\), their images form a basis. Thus \(m_0=3\) for
\(\zeta=0\) and \(m_0=3^{\zeta+1}\) for \(\zeta\ge1\).
Set \(b=a^{g^{-1}}\), \(c_0=a^g\). Using \(g^3=1\),
\(dgd=g^{-1}\), \(f=dg\), \(a^\tau=a\) and the cycle on \(K\)
gives the exact conjugation rules
\[
\begin{array}{c|ccc}
 &a&b&c_0\\ \hline
 d&a^{-1}&c_0^{-1}&b^{-1}\\
 e&a^{-1}&b&c_0^{-1}\\
 f&c_0^{-1}&b^{-1}&a^{-1}
\end{array} \tag{*}
\]
For instance \(b^{e}=(a^{e^g})^{g^{-1}}=b\).
Since \(T\) has class two and \(D=T'\) has exponent three,
\[
 u_2=(c_0^{-4})^{ad}=b^4[a,b]^4,\qquad u_3=c_0^4.
\]
Thus \(a,b,c_0\) generate \(T\), and \(16\equiv1\pmod3\) gives
\[
 z_1=[u_2,u_3]=[b,c_0],\qquad z_2=[u_3,u_1]=[c_0,a],\qquad
 z_3=[u_1,u_2]=[a,b].
\]
These three elements form a basis of \(D\).
We have \(u_2=b^4z_3\), \(z_3^t=z_3^{-1}\) and \(z_3^\ell=z_1^{-1}\).
For \(1\le j,k,h\le3\) we therefore obtain
\[
 \mathcal C(m_0)\colon\quad
 \begin{aligned}
 &u_2^t=u_2z_3,\qquad u_3^t=u_3^{-1},\qquad
 u_2^\ell=u_2^{-1}z_3z_1^{-1},\\
 &u_j^{m_0}=[u_j,u_k]^3=[[u_j,u_k],u_h]=1.
 \end{aligned}
\]
For \(\zeta\ge1\) put \(s=3^\zeta\). By \eqref{eq:pres} and
Proposition~\ref{prop:Bzeta-characterization}, \(1\ne a^s\in D\).
Now \(\tau\) fixes \(a\) and inverts \(b,c_0\), so
\(C_D(\tau)=\langle z_1\rangle\). Hence \(a^s=z_1^\varepsilon\)
for a unique \(\varepsilon=\pm1\). Conjugating by \(g\) and \(g^{-1}\)
gives \(c_0^s=z_3^\varepsilon\) and \(b^s=z_2^\varepsilon\).
Since \(3\mid s\), the corresponding relations on the fixed words are
\[
 \mathcal P(s,\varepsilon)\colon\quad u_j^s=z_j^\varepsilon\quad(1\le j\le3).
\]
We obtain the candidate presentations
\begin{align*}
 (\star_0)\quad G_*&=\langle r,t,\ell\mid\mathcal R(3,1),\mathcal C(3)\rangle,\\
 (\star_{\zeta,\varepsilon})\quad G_{\zeta,\varepsilon}
 &=\langle r,t,\ell\mid\mathcal R(3s,1),\mathcal C(3s),
 \mathcal P(s,\varepsilon)\rangle .
\end{align*}

In either presentation \(U=\langle u_1,u_2,u_3\rangle\) is normal by
the word identities and \(\mathcal C(m_0)\). The regular quotient has order at most
\(24\). Collecting in class at most two gives \(|U|\le3^6\) for \(\zeta=0\).
For \(\zeta\ge1\), \(\mathcal P(s,\varepsilon)\) expresses each basic
commutator as a central power of a generator, so every element has the
form \(u_1^j u_2^k u_3^h\) with exponents modulo \(m_0\).
Thus \(|U|\le m_0^3\), giving an upper bound of \(24|B_\zeta|\) in both cases.

\stephead{The construction.}
To attain these bounds, take the action \((*)\) of \(G(0,1)\cong S_4\).
For \(\zeta=0\) take \(B_0\) as defined in \eqref{eq:B-zero}.
Take \(a,b,c_0\) to be the three standard basis vectors in the first
factor with zero second coordinate. The determinant-one signed permutations
in \((*)\) act diagonally, preserving the cross product.
For \(\zeta\ge1\) use \(B_\zeta\) with generators as in \eqref{eq:comm-rel}
and set \((a,b,c_0)=(a_1^\varepsilon,a_2^\varepsilon,a_3^\varepsilon)\).
The signed permutations lift to automorphisms by
Proposition~\ref{prop:Bzeta-characterization} and its proof.
Passing from \(\varepsilon=1\) to \(\varepsilon=-1\) is a change of
the ordered generating triple, not an automorphism of the fixed group
\(B_\zeta\): simultaneous inversion leaves the three commutators unchanged
and inverts the \(s\)-th powers, while the lifted signed permutations
act by the same matrices on both triples. Thus both signs are realized.

\stephead{Step 3: Case (ii), the elementary abelian translation group.}
Here \(T\cong\Z_3^6\) and \(w=g^3\) generates \(O_3(H)\) of order three.
Thus \(O=T\rtimes\langle w\rangle\). Write \(T\) additively.
As \(D=[T,w]\le Z(O)\), we have \(T(w-1)=D\) and \(T(w-1)^2=0\).
Since \(T/D\) is generated by the images of the three conjugates
\(u_j\) and has dimension three, \(m_0=3\) and \(a=u_1\).
For \(j\in\Z_9\) put \(a_j=a^{g^j}\). As above,
\[
 a_j^d=-a_{-j},\qquad a_j^f=-a_{1-j},\qquad
 a_j^{e}=\begin{cases}
 a_j & j\equiv2\pmod3,\\
 -a_j & \text{otherwise}.
 \end{cases}
\]
In particular \((u_1,u_2,u_3)=(a_0,a_{-1},a_1)\).
Returning to multiplicative notation, put \(w_j=[u_j,w]\)
for \(1\le j\le3\). As \(a_{-1}^w=a_2\), the relation
\(u_2^\ell=u_2^{-1}w_2^{-1}\) follows. Hence our candidate is
\begin{align*}
 (\star\star)\quad G_2=\langle r,t,\ell\mid{}&
 \mathcal R(3,2),\quad u_2^t=u_2,\quad u_3^t=u_3^{-1},\quad
 u_2^\ell=u_2^{-1}w_2^{-1},\\
 &u_j^3=w_j^3=[u_j,u_k]=[u_j,w_k]=1,\\
 &[w_j,w_k]=[w_j,w]=1\quad(1\le j,k\le3)\rangle .
\end{align*}
In this presentation \(U=\langle u_j,w_j\mid 1\le j\le3\rangle\)
is elementary abelian of order at most \(3^6\) and is normalized by
\(w\), since \(u_j^w=u_jw_j\) and \(w_j^w=w_j\).
The word identities give \(u_j^r\in U\), and the displayed
relations together with those identities give \(u_j^t,u_j^\ell\in U\).
Since \(a=u_1^i\in U\) and \(U\) is abelian, we have
\(u_j^d=u_j^{a^{-1}r}=u_j^r\in U\). Since
\(w^d=w^\ell=w^{-1}\) and \(w^t=w\) in the complement presentation,
\((w_j)^h=[u_j^h,w^h]\in U\) as well, because \(w\) normalizes
\(U\). The involutions \(d,t,\ell\) therefore normalize \(U\), and
so does \(r=ad\). Hence \(U\unlhd G_2\). Modulo \(U\) the image
of \(r\) equals that of \(d\), so the quotient is a homomorphic
image of \(G(0,2)\). This gives \(|G_2|\le3^6\cdot72\).

\stephead{The construction.}
To realize the presentation, give \(M=\F_3^9\) the right action on
a basis \(v_j\) defined by the formulas for \(a_j\) above.
The three operators are involutions, \(e\) commutes with \(f\),
\(g\) shifts indices by one, and \((de)^2=e^g\) fixes the
vectors of residue zero and negates the others. Thus they give an
action of \(H=G(0,2)\). Put
\[
 T=M/M(w-1)^2,\qquad a=v_0+M(w-1)^2 .
\]
The subspace is invariant since \(w\) is conjugate only to \(w^{\pm1}\).
On each residue class modulo three, \(w\) is a three-cycle, so
\((w-1)^2=1+w+w^2\) has rank one and \(w-1\) has rank two on that
three-dimensional summand. Thus \(\dim T=6\) and
\(D=T(w-1)=\ker_T(w-1)\) has dimension three. The orbit of \(a\)
under \(g\) spans \(T\).

\stephead{Step 4a: Verification and uniqueness.}
In each construction, form \(G=T\rtimes H\) and take \(r=ad,\ t=e,\ \ell=f\).
The triple consists of involutions with \(t\ne\ell\) and \(t\ell=\ell t\).
Since \(a^{de}=a\) and \(|de|=4\), we have
\[
 (rt)^4=a^4,\qquad |rt|=4m_0,\qquad
 (rt)^{2m_0}=(de)^2=\tau,\qquad \tau^\ell=\tau t .
\]
Thus the triple recovers \(a\), hence \(H\) and all of \(T\), and the
map is M\"obius by Lemma~\ref{lem:mobius-criterion}. Its vertex count
is \(|G|/(8m_0)=3^\beta|T|/m_0\), a positive power of three.
The preceding word calculations verify the indicated presentation
in each construction. The orders attain the upper bounds, so the presentations
define the constructed groups and \(U=T\). In particular \(G/U\cong G(0,\beta)\),
which is \(S_4\) in Case (i) and \(G(0,2)\) in Case (ii). Every map
considered at the outset gives a quotient
of the corresponding presentation of the same order, so the resulting
isomorphism preserves the distinguished triple. Distinct pairs \((\beta,m_0)\) give
different group orders or valencies. For fixed \(\zeta\ge1\), the two
signs are distinguished by \(u_1^{3^\zeta}=[u_2,u_3]^\varepsilon\), since
\([u_2,u_3]\) has order three and a map isomorphism preserves the
fixed words by Lemma~\ref{lem:map-isomorphism}. Indeed, an isomorphism
between the two distinguished triples would force the same commutator to equal
its inverse, contradicting its order. Here isomorphism means ordinary
map isomorphism preserving the flag adjacencies, not equivalence up to
duality or Petrie duality (operations that change the roles of the
three types of flag adjacency).

\stephead{Step 4b: Minimality.}
In the constructed groups \(O=O_3(G)=T\rtimes O_3(H)\) and \(D=O'\).
On \(T/D\) the ordered images of \(a,b,c_0\) in Case (i), or
\(a_0,a_{-1},a_1\) in Case (ii), give the action \((*)\).
In Case (ii) these images form a basis since the three residue
classes give independent one-dimensional quotients modulo \(D\).
Thus \(T/D\) is the translation subgroup in
\(G/D\cong G(\alpha,\beta)\), with \(\alpha=\zeta\) for \(\zeta\ge1\) in
Case (i) and \(\alpha=1\) otherwise. In particular \(H/O_3(H)\)
acts faithfully on \((T/D)/\Phi(T/D)\) as \(V^-\) by
Remark~\ref{rem:f3s4-modules}.
On \(D\) the action is \(\Lambda^2 V^-\cong V^-\) in Case (i)
via commutators. In Case (ii) the map \(x+D\mapsto x(w-1)\)
identifies \(D\) with the tensor product of \(T/D\) with the sign
module, since \(d,f\) invert \(w\) and \(e\) centralizes it. Hence \(D\) is simple in
both cases. The subgroup \(K\) has no nonidentity fixed point on
either \(T/D\) or \(D\), by the diagonal signs in \((*)\).
Consequently \(N_T(K)=C_T(K)=1\) and \(N_G(K)=H\).

Since \(G/O\cong H/O_3(H)\) acts faithfully on
\((T/D)/\Phi(T/D)\), every element of \(C_G(O)\) acts trivially on
this quotient and therefore lies in \(O\); thus \(C_G(O)\le O\).
Also \(\Omega_1(Z(O))=D\) by the structure of \(B_\zeta\) in Case (i)
and by \(Z(O)=\ker_T(w-1)=D\) in Case (ii).
For \(1\ne N\unlhd G\), if \(N\cap O=1\) then
\([N,O]=1\), forcing \(N\le O\), a contradiction.
Thus \(N\cap O\) meets \(Z(O)\) nontrivially and contains an element
of order three in \(D\). Simplicity gives \(D\le N\).
Since \(G/D\cong G(\alpha,\beta)\), Lemma~\ref{lem:quotient-closed-abelian}
shows that \(O_3(G/N)\) is abelian for every \(N>D\); the same holds
for \(N=D\) by construction. This proves minimality.
\end{proof}

\begin{rem}\label{min-reg}
The following table gives the invariants of the minimal maps.
Here \(H=N_G(K)\), and \(\zeta\ge1\) and \(\varepsilon=\pm1\) in
the middle row.
\begin{center}
\small
\setlength{\tabcolsep}{4pt}
\begin{tabular}{@{}lcccccc@{}}
\toprule
Map & \(|G|\) & Valency & Face length & Vertices & \(O_3(G)\) & \(H\)\\
\midrule
\(\MM_*\) & \(8\cdot3^7\) & \(12\) & \(9\) & \(3^6\) & \(B_0\) & \(S_4\)\\
\(\MM_{\zeta,\varepsilon}\) & \(8\cdot3^{3\zeta+4}\) & \(4\cdot3^{\zeta+1}\) &
\(3^{\zeta+2}\) & \(3^{2\zeta+3}\) & \(B_\zeta\) & \(S_4\)\\
\(\MM_{\mathrm{II}}\) & \(8\cdot3^8\) & \(12\) & \(9\) & \(3^7\) &
\(\Z_3^6\rtimes\Z_3\) & \(G(0,2)\)\\
\bottomrule
\end{tabular}
\end{center}
The maps \(\MM_*\) and \(\MM_{\mathrm{II}}\) have the same type \((12,9)\) but
different group orders and vertex counts.
In Case (i), the right-conjugation convention gives
\((r\ell)^3=(ag)^3=a a^{g^{-1}}a^{g^{-2}}g^3=abc_0\).
The images of \(a,b,c_0\) form a basis modulo \(\Phi(T)\), so
\(abc_0\notin\Phi(T)\). For \(B_0\) its order is three by the
exponent-three property; for \(B_\zeta\), \(\zeta\ge1\), its order is
\(3^{\zeta+1}=m_0\) by Proposition~\ref{prop:Bzeta-characterization}. Since \(g\) has order three,
the face length is \(3m_0\). In Case (ii), \((r\ell)^3\in Tw\)
has cube one because \(1+w+w^2=(w-1)^2=0\) on \(T\).
The image of \(r\ell\) in \(H\) has order nine, proving equality.
The \(3\)-core of \(\MM_*\) and of \(\MM_{\mathrm{II}}\) has exponent three, and
that of \(\MM_{\zeta,\varepsilon}\) with \(\zeta\ge1\) has exponent
\(3^{\zeta+1}\). Note that \(\MM_{\mathrm{II}}\) and
\(\MM_{2,\pm1}\) all have \(3^7\) vertices; they are distinguished by
their valencies \(12\) and \(108\).
All entries agree for the two signs at a fixed \(\zeta\), although the
power--commutator relation for the distinguished generators distinguishes the maps.
All these maps are nonorientable because they contain a one-sided
cycle. If \(v=|rt|\) and \(f_0=|r\ell|\), the edge and face counts are
\(|E|=|G|/4\) and \(|F|=|G|/(2f_0)\), so \(\chi=|V|-|E|+|F|\);
in terms of the group order the Euler characteristic
and nonorientable genus are
\[
 \chi=\frac{|G|}{2v}-\frac{|G|}{4}+\frac{|G|}{2f_0},
 \qquad h=2-\chi.
\]
In particular, the topological invariants are as follows.
\begin{center}
\begin{tabular}{lrr}
\toprule
Map & Euler characteristic & Nonorientable genus\\
\midrule
\(\MM_*\) & \(-2673\) & \(2675\)\\
\(\MM_{\zeta,\varepsilon}\) & \(7\cdot3^{2\zeta+2}-2\cdot3^{3\zeta+4}\) &
\(2-7\cdot3^{2\zeta+2}+2\cdot3^{3\zeta+4}\)\\
\(\MM_{\mathrm{II}}\) & \(-8019\) & \(8021\)\\
\bottomrule
\end{tabular}
\end{center}
\end{rem}

\begin{rem}
A rigidity property of \(\Aut(B_\zeta)\) shows that the
complement \(G(0,2)\) cannot act faithfully on \(B_\zeta\); the proof is
recorded in Remark~\ref{rem:aut-B-zeta} in
Appendix~\ref{app:supplementary}. This excludes the combination
\(T\cong B_\zeta\) with complement \(G(0,2)\) in
Proposition~\ref{prop:O3-3}, complementing the direct argument
given there.
\end{rem}

\subsection{Proofs of the main results}
\begin{proof}[Proof of Theorem~\ref{thm:main}]
Lemma~\ref{lem:prime-bound} and Proposition~\ref{prop:unique-two-map}
give \(p=3\) and nonnormality. Lemma~\ref{lem:three-structure}
identifies the regular quotient by \(O_3(G)\). For an abelian \(3\)-core
apply Proposition~\ref{prop:abelian-o3}. Otherwise take the minimal
regular quotient given by Lemma~\ref{reg-mini}. Its core has the
asserted properties by Lemmas~\ref{lem:O3-1} and~\ref{lem:O3-2},
and Proposition~\ref{prop:minimal-nonabelian} classifies the
possibilities.
\end{proof}

\begin{proof}[Proof of Corollary~\ref{small-order}]
By \eqref{eq:abelian-count} and Proposition~\ref{prop:abelian-o3},
the abelian cases correspond bijectively to the solutions of
\(2\alpha+\beta=n\) with \(\alpha\ge0,\ \beta\ge1\).
The possible values of \(\alpha\) are precisely
\(0,\dots,\lfloor(n-1)/2\rfloor\), and distinct values give distinct
valencies \(4\cdot3^\alpha\) by \eqref{eq:abelian-count}; hence there
are \(1+\lfloor(n-1)/2\rfloor=\lfloor(n+1)/2\rfloor\)
such pairs.

If \(O_3(G)\) is nonabelian, choose \(N\) as in Lemma~\ref{reg-mini}.
By \eqref{eq:vertex-index} and Remark~\ref{min-reg},
\[
 |\mathcal V(\MM)|=[N:N\cap H_0]\,|\mathcal V(\MM/N)|\ge |\mathcal V(\MM/N)|\ge3^5 .
\]
If \(|\mathcal V(\MM)|=3^5\), the vertex counts agree. Since \(|N|\) is odd,
\eqref{eq:vertex-intersection} forces \(N=1\),
so the map is minimal. The two possibilities are precisely
\(\MM_{1,1}\) and \(\MM_{1,-1}\). The abelian cases at this order are
\(\MM(0,5),\MM(1,3),\MM(2,1)\).
\end{proof}

\section{Constructions and a further question}\label{exam}

We first construct maps whose \(3\)-cores have derived length two and
unbounded nilpotency class. We then realize every positive integer as
the derived length of a \(3\)-core. We use right actions over \(k=\F_3\).

\begin{prop}\label{nilpotence-class}
For every integer \(q\ge2\), there exists a M\"obius regular \(3\)-map
whose \(3\)-core has nilpotency class \(3^{q-1}\) and derived length two.
\end{prop}
\begin{proof}
Let \(q\ge2\), \(n=3^q\), \(\mu=n/3\), and put
\[
 L=G(0,q)=\langle d,e,f\rangle,\qquad
 g=df,\qquad c=(de)^2,\qquad K_0=\langle e,c\rangle.
\]
Here \(c\) and \(K_0\) are as in Remark~\ref{con:model-family}, and
the notation \(g=df\) agrees with that remark as well; note that
\(c\) is also the half-turn of the rotation of the map constructed
below, in agreement with the notation of Section~\ref{sec:proofs}.
By Remark~\ref{con:model-family}, \(K_0\cong\Z_2^2\),
\(|g|=n\), \(O_3(L)=\langle g^3\rangle\), and \(c^f=ce\).
On the \(k\)-space \(M\) with basis \(v_i\), \(i\in\Z_n\), set
\[
 v_i^d=-v_{-i},\qquad v_i^f=-v_{1-i},\qquad
 v_i^e=s_i v_i,\qquad
 s_i=\begin{cases}
  1 & \text{if } i\equiv2\pmod3,\\
 -1 & \text{otherwise}.
 \end{cases}
\]
These involutions give a right action of \(L\). Indeed, \(g\) shifts
\(v_i\) to \(v_{i+1}\), \(s_{1-i}=s_i\), and \(c\) acts on \(v_i\)
by \(s_i s_{-i}=s_{i-1}\). Thus \(ef=fe\), \(c^2=1\) and
\(e^{df}=c=(ed)^2\), as required.

Write \(M_j=M(g^3-1)^j\) for \(0\le j\le\mu\). These are
\(L\)-submodules since \(\langle g^3\rangle\) is normal in \(L\).
For \(h=0,1,2\) let \(W_h\) be the span of all \(v_i\) with
\(i\equiv h\pmod3\). These are the three distinct nontrivial
\(K_0\)-weight spaces; since \(3\nmid|K_0|\), every submodule is the
direct sum of its intersections with them. Each \(W_h\) is a regular
module (isomorphic to the group algebra) for
\[
 k\langle g^3\rangle\cong k[u]/(u^\mu),\qquad u=g^3-1.
\]
Thus each intersection is \(W_hu^j\) for some \(j\), and cycling the
spaces by \(g\) forces the same \(j\) for all three. Consequently
\[
 M=M_0>M_1>\cdots>M_\mu=0,\qquad \dim_k M_j=3(\mu-j)
\]
is the full submodule chain. In the ordered basis
\((\bar v_0,\bar v_2,\bar v_1)\) of \(M/M_1\), the action is
\(V^-\) from Remark~\ref{rem:f3s4-modules}, with \(O_3(L)\) acting
trivially, so the action is inflated from \(L/O_3(L)\cong S_4\).

Form \(G=M\rtimes L\), viewing \(M\) as an additive group, and put
\[
 r=v_0d,\qquad t=e,\qquad \ell=f.
\]
Since \(d\) and \(e\) both negate \(v_0\), \(r\) is an involution and
\(de\) fixes \(v_0\). Hence
\[
 |rt|=12,\qquad (rt)^4=v_0,\qquad (rt)^6=c.
\]
Thus \(\langle r,t,\ell\rangle\) contains \(v_0\), hence \(d,e,f\)
and the entire \(g\)-orbit of \(v_0\), so it equals \(G\). The involutions \(t,\ell\)
are distinct and commute. Since \(c^\ell=ct\) and
\([G:\langle r,t\rangle]=3^{n+q-1}\), Lemma~\ref{lem:mobius-criterion}
gives a M\"obius regular \(3\)-map.

Its \(3\)-core is \(O=M\rtimes\langle g^3\rangle\), since
\(G/O\cong S_4\). Both factors are abelian, and
\([M_j,\langle g^3\rangle]=M_{j+1}\) for \(0\le j<\mu\).
It follows that \(\Gamma_{j+1}(O)=M_j\) for \(1\le j\le\mu\).
In particular, \(O'=M_1\ne0\) is abelian and
\[
 \operatorname{cl}(O)=3^{q-1},\qquad \operatorname{dl}(O)=2.
\]
The ordered basis above identifies the regular quotient by \(M_1\) with
\(\MM(1,q)\), including the distinguished triple. As \(r\ell=v_0g\),
\((r\ell)^n=\sum_{i\in\Z_n}v_i\ne0\), so the face length is \(3n\).
By Remark~\ref{con:model-family}, the face length in \(\MM(1,q)\)
is \(3^{\max\{2,q\}}=n\). Since the valency is unchanged and \(M_1\)
has odd order, the projection branches only at the faces, with index
three at every face.
\end{proof}

\begin{prop}\label{prop:derived-length}
For every integer \(d_0\ge1\), there exists a M\"obius regular \(3\)-map
whose \(3\)-core has derived length \(d_0\).
\end{prop}
\begin{proof}
Fix an integer \(d_0\ge1\) and put \(L=2^{d_0-1}\).
Let \(A\) be the free associative algebra over \(k\) on \(X,Y,Z\)
modulo the ideal spanned by all words of length greater than \(L\).
Let \(A_j\) be its homogeneous component of degree \(j\) and
\(J=\bigoplus_{j=1}^L A_j\). Since \(J^{L+1}=0\), the group \(1+J\)
has order \(3^{\dim_k J}\). Put
\[
 x=1+X,\qquad y=1+Y,\qquad z=1+Z,\qquad
 P=\langle x,y,z\rangle\le1+J.
\]
For \(u,v\in J\), our commutator convention gives
\[
 [1+u,1+v]-1=(1+u)^{-1}(1+v)^{-1}(uv-vu).
\]
It follows by induction that \(P^{(i)}\le1+J^{2^i}\), starting with
\(P^{(0)}=P\). In particular, \(P^{(d_0)}=1\).

To prove the reverse bound, start with \((x_0,y_0,z_0)=(x,y,z)\)
and set
\[
 (x_{i+1},y_{i+1},z_{i+1})
   =([y_i,z_i],[z_i,x_i],[x_i,y_i]).
\]
All three entries at step \(i\) belong to \(P^{(i)}\).
For \(h=2^i\le L\), the degree-\(h\) components of
\(x_i-1,y_i-1,z_i-1\) are linearly independent. Indeed, this holds
at \(i=0\). If the components are \(U,V,W\) and \(2h\le L\), the
commutator identity gives the next components as
\[
 VW-WV,\qquad WU-UW,\qquad UV-VU.
\]
Concatenation identifies \(A_h\otimes_k A_h\) with \(A_{2h}\), since
every word of length \(2h\) splits uniquely into two words of length
\(h\). Extending \(U,V,W\) to a basis of \(A_h\), we see that the
three differences involve disjoint pairs of basis tensors and are
linearly independent. Thus \(P^{(d_0-1)}\ne1\) and
\(\operatorname{dl}(P)=d_0\).

Every signed permutation of \(x,y,z\) extends to an automorphism of
\(A\). For instance, \(x\mapsto y^{-1}\) corresponds to
\(X\mapsto(1+Y)^{-1}-1\in J\). Such substitutions respect the
truncation, and the inverse signed permutation gives the inverse
substitution. They stabilize \(P\), and the map
\(1+u\mapsto u+J^2\) induces \(P/\Phi(P)\cong J/J^2\) since it is
onto and \(P\) has three generators. Take
\[
 \begin{aligned}
 (x^d,y^d,z^d)&=(x^{-1},z^{-1},y^{-1}),\\
 (x^e,y^e,z^e)&=(x^{-1},y,z^{-1}),\\
 (x^f,y^f,z^f)&=(z^{-1},y^{-1},x^{-1}).
 \end{aligned}
\]
Signed permutations are distinguished by their matrices on
\(P/\Phi(P)\), which here are the generators of the faithful
representation \(V^-\) in Remark~\ref{rem:f3s4-modules}.
Thus \(d,e,f\) generate a copy of \(S_4=G(0,1)\) in \(\Aut(P)\).
Form
\[
 G=P\rtimes S_4,\qquad r=xd,\qquad t=e,\qquad \ell=f.
\]
As \(d\) and \(e\) invert \(x\), \(r\) is an involution and
\(de\) fixes \(x\). Also \(t,\ell\) are distinct commuting
involutions. With \(\nu=|x|\) we obtain
\[
 |rt|=4\nu,\qquad (rt)^4=x^4,\qquad
 c=(rt)^{2\nu}=(de)^2.
\]
Since \(\nu\) is odd, \(\langle r,t,\ell\rangle\) contains \(x\),
hence \(d,e,f\) and all three generators of \(P\), so it equals \(G\).
By Remark~\ref{con:model-family},
\(c^\ell=ct\), and the vertex count is \(3|P|/\nu\).
Lemma~\ref{lem:mobius-criterion} now gives a M\"obius regular
\(3\)-map. Since \(G/P\cong S_4\), its \(3\)-core is \(P\) and
has derived length exactly \(d_0\).
\end{proof}

\medskip
\begin{rem}\label{rem:example-quotients}
Both constructions lead back to the minimal maps. In
Proposition~\ref{nilpotence-class}, reduce the indices of the basis
vectors modulo nine and then factor out the image of \((g^3-1)^2\).
Together with \(G(0,q)\twoheadrightarrow G(0,2)\) this gives a
surjection onto the explicit construction of \(\MM_{\mathrm{II}}\). Indeed, the signs
depend only on the residue modulo three, and \(v_0\) maps to the
distinguished vector in that construction.

In Proposition~\ref{prop:derived-length}, for \(d_0\ge2\) truncate at degree two.
The resulting three-generator group has class at most two and
exponent three. Its independent linear terms and the three independent
degree-two commutators give order at least \(3^6\), hence exactly
\(3^6\) by collection. It is \(B_0\), and the signed action on the
generators identifies the quotient map with \(\MM_*\).
For \(d_0\ge3\), \(x^3=1+X^3\ne1\) belongs both to the kernel and
to \(\langle r,t\rangle\), as \((rt)^4=x^4\).
Thus the projection to this minimal map branches at the vertices.
\end{rem}

\medskip
\noindent\textbf{A further question.}
Theorem~\ref{thm:main} classifies the maps with abelian \(3\)-core
and identifies the minimal maps with nonabelian \(3\)-core.
The minimal-quotient method does not extend directly beyond the
minimal case. For a minimal map, \(D=O'\) is contained in every
nontrivial normal subgroup of \(G\); it is a simple \(S_4\)-module,
and the regular quotient by \(D\), which has abelian \(3\)-core,
provides the starting point for determining the extension.
For a general class-two core, \(G/D\) is still a regular map with distinguished generators and
abelian \(3\)-core, but \(D\) need not be minimal normal: the
extension of \(O/D\) by \(D\) and the liftings of the distinguished
generators are no longer determined by the quotient.
Can one classify, up to isomorphism, all M\"obius regular \(3\)-maps
whose \(3\)-core \(O\) is nonabelian of nilpotency class two, that is,
\(1\ne O'\le Z(O)\)?

\appendix
\section{Supplementary results}\label{app:supplementary}

\subsection{Two module-theoretic restrictions}\label{app:optional}

The following two lemmas explain why the abelian family of
Remark~\ref{con:model-family} uses the module \(V^-\) and why no
two-dimensional \(3\)-core occurs. They are not used in the
classification below.

\begin{lem}\label{lem:O3-module}
Let \(\MM=\MM(G;r,t,\ell)\) be a M\"obius regular \(3\)-map of valency at
least four. If \(O_3(G)\cong\Z_3^3\), then \(O_3(G)\cong V^-\) as a
\(G/O_3(G)\)-module, and \(N_G(K)\cong S_4\).
\end{lem}
\begin{proof}
Put \(O=O_3(G)\), \(H_0=\langle r,t\rangle\), \(w=rt\) and
\(\bar G=G/O\cong S_4\), and recall \(H_0\cap H_0^\ell=K\) from
\eqref{eq:vertex-intersection}. We first show that the core
\((H_0)_G=1\). Otherwise \((H_0)_G\) is a nontrivial subgroup of \(K\).
Since \(K=\langle c,t\rangle\) and \(\langle w\rangle\) meets \(K\) in
\(\langle c\rangle\), the elements \(t\) and \(ct\) do not lie in
\(\langle w\rangle\); moreover \(c^r=c\), \(t^r=tw^{-2}\) and
\((ct)^r=ctw^{-2}\). If \((H_0)_G\) were \(\langle t\rangle\) or
\(\langle ct\rangle\), normality under \(r\) would put \(w^{-2}\)
into \((H_0)_G\cap\langle w\rangle=1\), contrary to \(|rt|\ge4\).
Hence \((H_0)_G\) contains \(c\)
or \(tc\); since \(c^\ell=ct\) and \((H_0)_G\unlhd G\), it equals \(K\),
so \(K\unlhd G\) and \(G=K\langle r,\ell\rangle\). The cyclic Sylow
\(3\)-subgroup of the dihedral group \(\langle r,\ell\rangle\) is then a
Sylow \(3\)-subgroup of \(G\), forcing \(O\) to be cyclic, a
contradiction.

Since \([G:H_0]\) is a power of three, \(H_0\) contains a Sylow
\(2\)-subgroup of \(G\), so \(O_2(G)\le H_0\); together with
\((H_0)_G=1\) this gives \(O_2(G)=1\). By
Lemma~\ref{lem:three-structure}, \(G\) is a \(\{2,3\}\)-group, hence
\(F(G)=O\), and Proposition~\ref{prop:fitting-centralizer} gives
\(C_G(O)\le O\). As \(O\) is abelian, \(C_G(O)=O\). Thus \(O\) is a
faithful simple \(\bar G\)-module, so \(O\cong V^+\) or \(V^-\) by
Remark~\ref{rem:f3s4-modules}, and \(O\) is minimal normal in \(G\).
By Frattini's argument (if \(P\) is a Sylow \(p\)-subgroup of
\(N\unlhd G\), then \(G=NN_G(P)\)), applied to the normal subgroup
\(KO\) and its Sylow \(2\)-subgroup \(K\), we get \(G=ON_G(K)\).
Both \(O\unlhd G\) and \(N_G(K)\) normalize \(O\cap N_G(K)\), so
\(O\cap N_G(K)\unlhd G\). Since \(O\) is minimal normal in \(G\), we
have \(O\cap N_G(K)=O\) or \(O\cap N_G(K)=1\). In the first case
\(O\le N_G(K)\), giving \(K\unlhd G\) and contradicting
\((H_0)_G=1\). Hence \(O\cap N_G(K)=1\), \(G=O\rtimes N_G(K)\) and
\(N_G(K)\cong S_4\).

It remains to exclude \(O\cong V^+\). Since \(\bar G\cong S_4\), the
image of \(rt\) has order four, so \((rt)^4\in O\) and
\(|rt|\ge4\) is a multiple of four. If \(|rt|=4\), then
\(H_0\cong\mathbb D_8\) and \(c=(rt)^2\);
now \(t^r=(rt)^2t=ct\in K\), \(c^r=c\), \(t^\ell=t\) and
\(c^\ell=ct\in K\), so \(r,t,\ell\) all normalize \(K\), giving
\(K\unlhd G\), a contradiction. Suppose therefore that \(|rt|>4\), and
write \(rt=ab\) with \(a\in O\) and \(b\in N_G(K)\) (uniquely); then
\(|b|=4\). Since \(rt\) centralizes \((rt)^4\) and \(O\) is abelian,
\(b\) centralizes \((rt)^4\ne1\). But for the representation \(\pi_1\)
given by \(V^+\), no element of order four has eigenvalue one: all such
elements are conjugate in \(S_4\), and \(\pi_1(b)\) has characteristic
polynomial \((\lambda+1)(\lambda^2+1)\) over \(\F_3\), which has no
root \(1\). This contradiction proves \(O\cong V^-\).
\end{proof}

\begin{lem}\label{lem:O3-not-Z32}
Let \(\MM(G;r,t,\ell)\) be a M\"obius regular \(3\)-map of valency at least four. Then \(O_3(G)\not\cong\Z_3^2\).
\end{lem}
\begin{proof}
Suppose \(O\cong\Z_3^2\) and put \(\bar G=G/O\cong S_4\). Then \(O\) is
a two-dimensional \(\F_3\bar G\)-module. By the simultaneous
eigenspace argument in Remark~\ref{rem:f3s4-modules}, the normal
Klein four subgroup \(KO/O\) acts trivially on it. Hence \(K\) centralizes \(O\), and
\(KO=O\times K\) has \(K\) as a characteristic subgroup. By the
correspondence theorem \(KO\unlhd G\), so \(K\unlhd G\). Then
\(G=K\langle r,\ell\rangle\), and the cyclic Sylow \(3\)-subgroup of
\(\langle r,\ell\rangle\) is a Sylow \(3\)-subgroup of \(G\),
contradicting \(O\cong\Z_3^2\).
\end{proof}

\subsection{A rigidity property of \(\Aut(B_\zeta)\)}\label{app:aut}

\begin{rem}\label{rem:aut-B-zeta}
We record a rigidity property of \(\Aut(B_\zeta)\) that explains why the complement \(G(0,2)\) cannot act on \(B_\zeta\). Let \(\zeta\ge1\), \(P=B_\zeta\), \(V=P/\Phi(P)\), and let \(\rho\colon\Aut(P)\to\GL(V)\) be the natural map. By the last two parts of the proof of Proposition~\ref{prop:Bzeta-characterization}, \(\rho(\Aut(P))=\pi_2(S_4)=\SO(3,\F_3)\), and the lifts \(\varphi_g\) form a subgroup \(S_0\cong\pi_2(S_4)\) on which \(\rho\) is injective; hence \(\Aut(P)=N\rtimes S_0\) with \(N=\ker\rho\). If \(\varphi\in N\), then \(\varphi(a_j)=a_ju_j\) with \(u_j\in\Phi(P)=Z(P)\), and conversely every \(u=(u_1,u_2,u_3)\in\Phi(P)^3\) defines \(\varphi_u\in\Aut(P)\) by von Dyck's theorem. Thus \(N=\{\varphi_u\mid u\in\Phi(P)^3\}\) is a \(3\)-group of order \(3^{9\zeta}\) that fixes \(P'\) pointwise.

Write \(\Phi(P)\) additively with basis \(z_j=a_j^3\), and put \(u_j=\sum_i u_{ij}z_i\), \(U=(u_{ij})\in\operatorname{Mat}_3(\Z/3^\zeta\Z)\). Then \(\varphi_u|_{\Phi(P)}=I+3U\), and \(\varphi_u\circ\varphi_v=\varphi_w\) with \(W=U+V+3UV\). From this, \(\varphi_u^3=1\) if and only if \(3U\equiv0\), that is, \(U=3^{\zeta-1}U_0\) with \(U_0\in\operatorname{Mat}_3(\F_3)\). Hence
\[
 \Omega:=\Omega_1(N)=\{\varphi_u\mid u_j\in P'\}\cong\operatorname{Mat}_3(\F_3)=\End(V)
\]
is elementary abelian, \(\Omega\le Z(N)\), and conjugation by \(S_0\) acts by \(U_0\mapsto\sigma U_0\sigma^{-1}\).

The only one-dimensional \(S_0\)-invariant subspace of \(\End(V)\) is \(\F_3I\). Indeed, any such line is fixed pointwise by the Klein four subgroup of \(S_4\) (every linear character of \(S_4\) is trivial on it) and by every element of order three; a matrix on the line therefore commutes with the diagonal Klein four subgroup and with the cyclic permutation of the three coordinates, so it is diagonal with equal diagonal entries, hence scalar. The corresponding automorphism is the power automorphism
\[
 \psi\colon a_j\longmapsto a_ja_j^s=a_j^{1+s},\qquad \psi(x)=x^{1+s}\ (x\in P),
\]
which is well defined because \(P\) has class two, \(P'\) has exponent three and \(3\mid\binom{1+s}{2}\), and bijective because \(\gcd(1+s,m)=1\). Power automorphisms commute with every automorphism, so \(\langle\psi\rangle=C_\Omega(S_0)\cong\Z_3\).

As an application, suppose that \(G(0,2)\) embeds in \(\Aut(P)\) via \(\iota\colon G(0,2)\hookrightarrow\Aut(P)\), and put \(\bar\iota=\rho\circ\iota\). By Remark~\ref{con:model-family}, \(|G(0,2)|=72\) and \(O_3(G(0,2))=\langle(df)^3\rangle\cong\Z_3\). Since \(N\) is a \(3\)-group, \(G(0,2)\cap N\) is a normal \(3\)-subgroup of \(G(0,2)\) of order at most three; hence \(\bar\iota\) maps onto \(S_0\) and \(\ker\bar\iota=O_3(G(0,2))\). Hence \(\iota(O_3(G(0,2)))\) is an \(S_0\)-invariant line of \(\Omega\) (as \(\Omega\le Z(N)\)), so it equals \(\langle\psi\rangle\) and is central in \(\Aut(P)\). This makes \(O_3(G(0,2))\) central in \(G(0,2)\), contrary to \(Z(G(0,2))=1\); indeed \(d\) inverts \((df)^3\), since \(d(df)^3d=(fd)^3=(df)^{-3}\). Thus \(G(0,2)\) is not a subgroup of \(\Aut(B_\zeta)\). In the notation of Proposition~\ref{prop:O3-3}, this excludes the combination \(T\cong B_\zeta\) with complement \(G(0,2)\), complementing the direct argument given there.
\end{rem}

\medskip

\noindent\textbf{Acknowledgements.} The first author is partially supported by the National Natural Science Foundation of China (Grant Nos. 12350710787, 12622101, 12571016, 12601074). The second author is partially supported by the National Natural Science Foundation of China (Grant No. 12471332).

\medskip

\noindent\textbf{Data availability.} No datasets were generated or
analysed in this study.

\medskip

\noindent\textbf{Disclosure statement.} The authors have no relevant
financial or non-financial competing interests to disclose.

\medskip

\noindent\textbf{Use of AI.} The authors used AI tools to improve the
writing of the initial version of this manuscript and to make the
proofs of the theorems more rigorous and concise. In particular,
Proposition~\ref{prop:derived-length} was completed with the assistance
of AI. The authors have checked all AI-assisted material and take full
responsibility for the content of the paper.

\end{document}